\documentclass[11pt]{article}   

\usepackage{graphicx}

\usepackage{latexsym,amsfonts,amsmath,theorem,amssymb}
\usepackage{stmaryrd,array,tabularx,bbm}
\usepackage{pstricks,graphicx}

\usepackage{a4wide}

\usepackage{color}
\usepackage{caption}
\usepackage{theorem}
\usepackage{hyperref}
\usepackage{cleveref}
\usepackage{framed}
\usepackage{blindtext}
\usepackage{float}
\usepackage{todonotes}
\usepackage{mathtools}

\usepackage[caption=false]{subfig}
\usepackage{algorithm}
\usepackage{algorithmicx}
\usepackage[noend]{algpseudocode}
\usepackage{tikz}
\usepackage{mathrsfs}

\algrenewcommand\algorithmicrequire{\textbf{Input:}}
\algrenewcommand\algorithmicensure{\textbf{Output:}}
\newtheorem{theorem}{Theorem}[section]
\newtheorem{lemma}[theorem]{Lemma}

\newenvironment{proof}{\begin{trivlist}
    \item[\hskip\labelsep{\bf Proof.}]}{$\hfill\Box$\end{trivlist}}

{\theoremstyle{plain} \theorembodyfont{\rmfamily}

\newtheorem{remark}[theorem]{Remark}}

\numberwithin{equation}{section}
\numberwithin{figure}{section}
\numberwithin{table}{section}

\renewcommand{\hat}{\widehat}
\newcommand{\vertiii}[1]{{\left\vert\kern-0.25ex\left\vert\kern-0.25ex\left\vert #1 
\right\vert\kern-0.25ex\right\vert\kern-0.25ex\right\vert}}

\title{Strong convergence and stability analysis of the stochastic Euler dynamics }

\author{Simon L.\ Cotter \qquad \qquad  Jonas Latz \qquad \qquad  Madalena Roque}
\date{\footnotesize Department of Mathematics, University of Manchester, UK\\
\url{simon.cotter@manchester.ac.uk}, \url{jonas.latz@manchester.ac.uk}, \url{madalena.roque@manchester.ac.uk}.}

\begin{document}
\maketitle
\begin{abstract}
The stochastic Euler dynamics are a continuous-time Markov process obtained when linearly interpolating a forward Euler approximation with independent, exponentially distributed stepsizes. Random timestep Euler methods have applications in chaotic dynamics and optimisation. In this work, we prove strong convergence of the stochastic Euler dynamics to the underlying ODE, complementing previous weak convergence proofs. Indeed for an ODE of type $u'=f(u)$ we show local convergence if $f$ is locally Lipschitz continuous and global convergence if $f$ is globally Lipschitz. We obtain error estimates for both local and global error bounds with respect to the mean stepsize. We also extend  previous stability analysis using Foster--Lyapunov criteria and derive a bound on the speed of convergence to stationarity. We derive the conditions on the mean stepsize and the ODE that ensure stability, represent these conditions using the stability domain, and compare the results with the deterministic forward Euler method. The paper ends with a series of numerical experiments that support our analytical results.
\end{abstract}


\section{Introduction}
Ordinary differential equations (ODEs) are widely used to model systems and processes that evolve over time. In cases where the analytical solution to an ODE cannot be obtained, numerical methods such as the forward Euler method approximate the solution through iterative discretisation. Recent studies have explored randomising these solvers, studying the convergence of a randomised trajectory  under grid refinement as well as the uncertainty quantification arising from numerical errors. Such studies lie within the broader scope of randomised numerical methods and in the scope of probabilistic numerics, e.g., \cite{HMT} and \cite{Henning}, respectively. In the context of ODEs, probabilistic numerics has often relied on Bayesian approaches based on Gaussian processes, see \cite{Chkrebtii2013,Skilling,tronarp2019}.  Conrad et al.\ \cite{Conrad2017} and Abdulle and Garegnani \cite{Abdulle2020} proposed an alternative approach by introducing randomness into numerical solvers. The former introduces additive Gaussian noise at each iterative step while the latter considers a random timestep numerical method.  

Building on the random timestep approach, Latz \cite{Latz2025} studies the forward Euler method with exponentially distributed random timesteps, which is the focus of our study. Through linear interpolation between the random timesteps, the method  is reformulated to a piecewise-deterministic Markov process with exponential waiting times. This is referred to as the \emph{stochastic Euler dynamics}, and results in a distinct framework for its subsequent convergence and stability analysis. The stochastic Euler dynamics offer an interesting contrast to the approach by \cite{Conrad2017} that has an underlying diffusion process.

\begin{figure}[h]
    \centering
\includegraphics[width=0.8\textwidth]{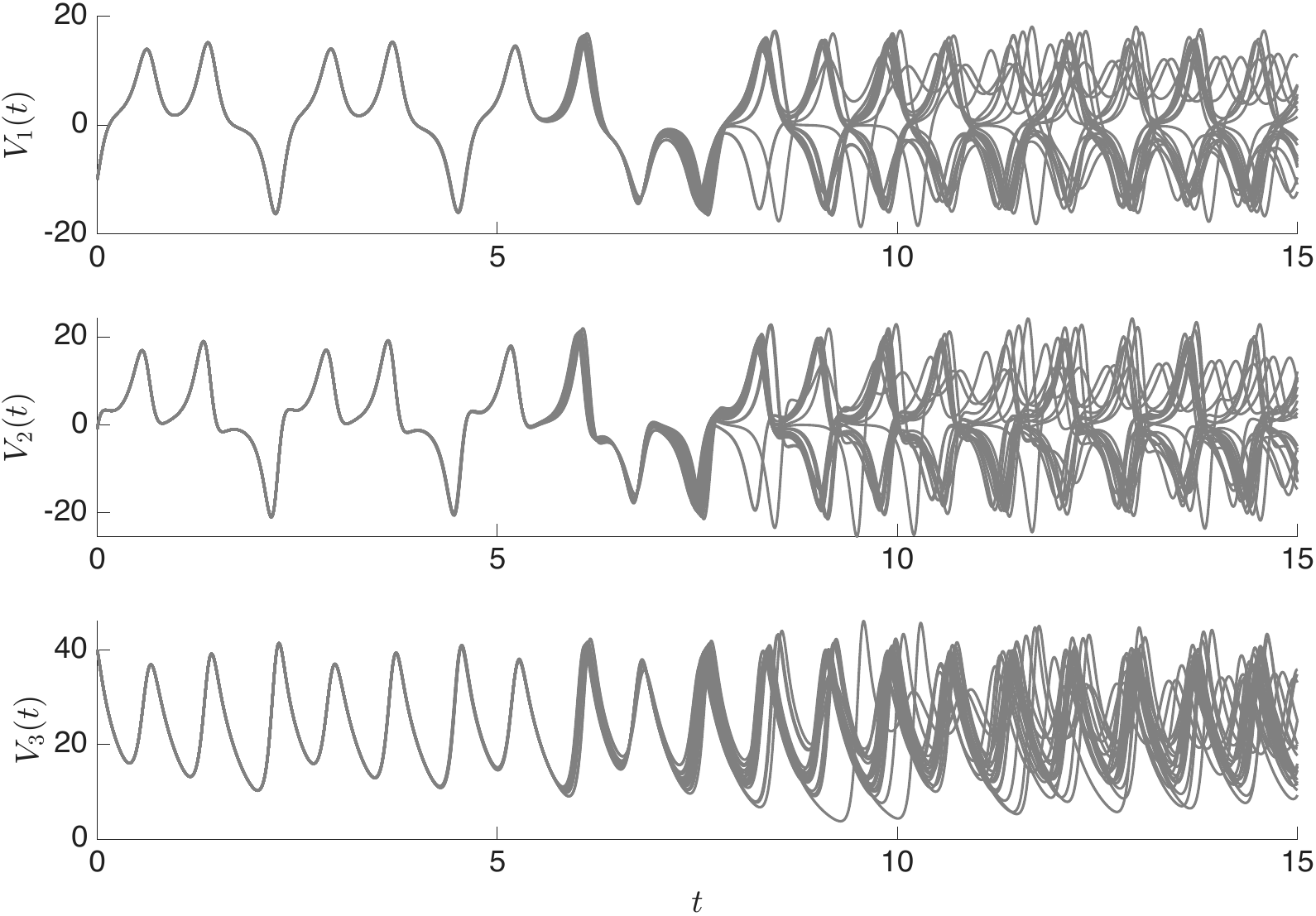} 
    \caption{20 Simulations of the stochastic Euler dynamics approximating the solution to the Lorenz-63 system, with stepsize parameter $h=10^{-4}$.} 
    \label{fig: Lorenz-63 SED trajectories}
\end{figure}

Random timestep methods are particularly relevant for chaotic dynamics, where numerical errors can be amplified over time and result in significant deviations between trajectories. In this case, a distribution of approximations can be more informative of the system's behaviour than a single trajectory. In Figure~\ref{fig: Lorenz-63 SED trajectories}, we show the distribution of the stochastic Euler dynamics when approximating the solution to the Lorenz-63 system \cite{Lorenz}, given by  
\begin{equation}
\begin{aligned}
    u_1' &= \sigma(u_2-u_1),\quad& u_1(0) = -10 \\ 
    u_2' &= u_1 (\rho-u_3) - u_2,\quad& u_2(0)
    =-1\\
    u'_3&= u_1u_2 - \beta u_3, \quad&u_3(0) = 40,
\end{aligned}
\label{eq: Lorenz-63}
\end{equation}
with parameters $(\sigma, \rho, \beta) = (10, 28, 8/3)$, for which the system exhibits chaotic behaviour. We implement the forward Euler method with exponentially distributed stepsizes with rate $1/h=10^4$, where $h$ is the mean stepsize. The figure illustrates the effect of random stepsizes on the solution trajectories, with small perturbations being amplified over time, resulting in trajectories diverging, yet remaining confined to a region of space. This behaviour is consistent with the underlying dynamics of the Lorenz attractor. Previous studies have investigated the effect of numerical discretisation on attracting sets of dynamical systems, see e.g. \cite{Grune,Kloeden-Lorenz}. The preservation of these attracting sets indicates the extent to which the qualitative features of the dynamics are preserved under discretisation. Further analysis is concerned with the statistical distribution of the trajectories on the attractor, characterised by invariant measures and studied within the framework of ergodic theory, see \cite{ErgodicTheory}. We anticipate the stochastic Euler dynamics to be a helpful tool in the context of randomised discretisation of chaotic dynamics.
Outside of chaotic dynamics, integrators with random timesteps appear more traditionally for the discretisation of low-regularity ODEs, see, e.g., \cite{Eisenmann, JENTZEN2009346, STENGLE199025}.
They have also been considered within stochastic optimisation in machine learning. The works presented in \cite{Latz2021,Yoshida2025}  relate to the present study as random learning rates within stochastic gradient descent (SGD) are analogous to random stepsizes in the forward Euler method. The stochastic Euler dynamics could contribute to the proposal of a new methodology, or to the analysis of old methodologies, for the training of neural networks.

The study of stochastic Euler dynamics in \cite{Latz2025} considers a linear ODE of the form $u'=Au$, $A\in \mathbb{R}^{d\times d}$, and derives local convergence and stability, with assumptions on the matrix $A$. The present work relaxes the assumptions on the vector field of the ODE, proves the same order of local convergence, and derives new necessary conditions for the stability of the stochastic Euler dynamics. We also derive a new strong global error bound in contrast to previously known weak convergence results. We illustrate our results in numerical experiments and return to the motivation of chaotic dynamics to illustrate some of our findings on the Lorenz-63 system described above. Overall, we give the stochastic Euler dynamics a stronger mathematical foundation and, thus, broaden their applicability significantly.
We first introduce the background necessary to understand the present analysis, followed by a discussion of our contributions and a statement of the main results of this work. 

\subsection{Background}
We recall the construction of the random timestep method and its continuous dynamics, as presented by Latz \cite{Latz2025}. Let $X:= \mathbb{R}^d$ for some $d\in \mathbb{N} := \{1,2,\ldots\}$, let  $\langle\cdot, \cdot \rangle $ be the Euclidean inner product and let $\|\cdot \|$ be the associated norm. Without loss of generality, we restrict our attention to autonomous ODEs of the form
\begin{equation}
    \begin{aligned}
    u'(t) &= f(u(t)), \hspace{5mm} (t>0)\\
    u(0) &= u_0,
    \end{aligned}
    \label{eq: ODE}
\end{equation}
where $f:X\rightarrow X$ is assumed to be either locally or globally Lipschitz continuous. A function $f$ is locally Lipschitz if for every point $u\in X$, there exists an $r>0$ and $L_{u,r}>0$ such that 
\begin{equation*}
\|f(x)-f(y)\|\leq L_{u,r} \|x-y\|\quad \text{for all }x,y\in B_r(u),
\end{equation*}
where $B_r(u):=\{x\in X: \|x-u\|< r\}$, and $L_{u,r}$ is its Lipschitz constant dependent on $u$ and $r$. In the case that $f$ is assumed to be globally Lipschitz, we have that the above condition is satisfied for all $x,y \in X$, with a single Lipschitz constant $L$. Throughout our analysis, we consider the region in which an exact solution of \eqref{eq: ODE} is guaranteed to exist and be unique as stated by the Picard--Lindelöf theorem, see Appendix A.2.3 in \cite{Iserles2008} for details.

To approximate the solution trajectory $(u(t))_{t\geq0}$ of the above ODE, we can implement the \emph{forward Euler method} iteratively, yielding the sequence 
\begin{align}
    \hat{u}_k = \hat{u}_{k-1} + h_k f(\hat{u}_{k-1})\quad(k\in \mathbb{N}), \qquad \hat{u}_0 = u_0,
\label{eq: FwdEulerMthd}
\end{align}
where $(h_k)_{k\in \mathbb{N}} \in (0,\infty)^{\mathbb{N}}$ is a sequence of stepsizes and $\hat{u}_K$ approximates $u(t_K)$, with $t_{K} := \sum_{k=1}^K h_k$ and $K \in \mathbb{N}. $ Linearly interpolating between two timesteps yields the approximated path $(\hat{u}(t))_{t\geq 0}$ denoted by 
\begin{align*}
   \hat{u}(t) : = \frac{t_K - t}{t_K - t_{K-1}}\hat{u}_{K-1} + \frac{t-t_{K-1}}{t_K - t_{K-1}}\hat{u}_K \quad (t\in [t_{K-1}, t_K], K \in \mathbb{N}).
\end{align*}
Choosing the stepsizes to instead be i.i.d exponential random variables $H_1, H_2,\ldots \sim \mathrm{Exp}(1/h),$ with $h = \mathbb{E}[H_1] > 0$ being the \emph{stepsize parameter}, defines the following iterative sequence referred to as the \emph{random timestep (forward) Euler method}:
\begin{align*}
    \widehat{V}_k = \widehat{V}_{k-1} + H_kf(\widehat{V}_{k-1}) \quad (k\in \mathbb{N}), \quad \widehat{V}_0 = u_0.
\end{align*}
Linearly interpolating between the random times $T_1, T_2,\ldots$, where $T_k-T_{k-1}=H_k (k\in \mathbb{N})$, and $T_0 = 0$, derives a piecewise linear approximation $(V(t))_{t\geq0}$ analogous to $(\hat{u}(t))_{t\geq0}$. A companion process $(\overline{V}(t))_{t\geq0}$ is defined to update to the current value of $V(t)$ at each jump time and remain constant until the subsequent jump. Together, the linearly interpolated path and the companion process   yield the  \emph{stochastic Euler dynamics} $(V(t), \overline{V}(t))_{t\geq 0}$ defined by 
\begin{equation*}
\begin{aligned}
    V'(t) & = f(\overline{V}(t)) \hspace{14mm} (t\in (T_{k-1},T_k], k\in \mathbb{N})\\
    \overline{V}'(t) &= 0 \hspace{24mm} (t \in (T_{k-1}, T_k], k\in \mathbb{N})\\
    V(T_{k-1}) & = V(T_{k-1}-) \hspace{32mm} (k\in \mathbb{N})\\
    \overline{V}(T_{k-1}) &= V(T_{k-1}-) \hspace{32mm} (k\in \mathbb{N})\\
    V(0) &= \overline{V}(0) = u_0,
\end{aligned}
\end{equation*}
where $g(t{-})= \lim_{t_{0}\uparrow t}g(t_0)$ for some function $g$ on $\mathbb{R}$. This forms an ODE with random jumps, defining a piecewise-deterministic Markov Process (PDMP), as introduced by Davis \cite{Davis}, with infinitesimal generator 
\begin{equation*}
\mathscr{A}_h\varphi(v, \bar{v}) : =
    \langle \nabla_v \varphi(v,\bar{v}), f(\bar{v})\rangle + \frac{1}{h}\left(\varphi(v,v) - \varphi(v,\bar{v})\right), 
\end{equation*}
where $\varphi$ is a continuously differentiable test function. 

\subsection{Contributions and main results}

The purpose of this paper is to establish strong convergence and stability results for the stochastic Euler dynamics. 

We recall that the local truncation error of the stochastic Euler dynamics was established for linear ODEs, where the vector field $f (u) = Au$, for some $A \in \mathbb{R}^{d\times d}$. Indeed, it was shown that the \emph{local root mean square truncation error} behaves as $\mathbb{E}[\|V(h) - u(h)\|^2]^{1/2} = O(h^2,h \downarrow 0).$ We prove a stronger result, showing that the same order of convergence holds for ODEs with a locally Lipschitz vector field $f$. This extends the applicability of the stochastic Euler dynamics to a greater range of problems. In particular, it allows us to apply our results to a chaotic system, such as Lorenz-63, which strongly motivated the random timestep method. The theorem below establishes the local convergence rate of the stochastic Euler dynamics for the ODE \eqref{eq: ODE}, with a locally Lipschitz vector field $f$.

\begin{theorem}\label{thm: LocalConvThm}
Let $(V(t), \overline{V}(t))_{t \geq 0}$ be the stochastic Euler dynamics corresponding to $u'=f(u)$, $u(0) =u_0$, with locally Lipschitz vector field $f$, and stepsize parameter $h$. Then,
\begin{equation*}
    \displaystyle
\mathbb{E}\left[\|V(h) - u(h) \|^2\right]^{1/2} = O(h^2;h \downarrow 0).
\end{equation*}
\end{theorem}

We further contribute to the strong convergence analysis of the stochastic Euler dynamics by considering the accumulation of errors over time and deriving a bound for the \emph{root mean square error} $\mathbb{E}[\|V(t)-u(t)\|^2]^{1/2}$ for a given $t > 0$. This complements previous weak convergence analysis and provides a global convergence rate. In Section~\ref{sec: globalconv counterexample} we highlight that a locally Lipschitz assumption on $f$ is insufficient for our analysis.  We therefore impose a stronger condition on the vector field, namely that $f$ is globally Lipschitz. Under this assumption, we establish the following global convergence rate for the stochastic Euler dynamics. 

\begin{theorem}\label{thm:globalconv} Let $(V(t), \overline{V}(t))_{t \geq 0}$ be the stochastic Euler dynamics corresponding to  $u'=f(u)$, $ u(0) =u_0$, with globally Lipschitz and continuously differentiable $f$, and stepsize parameter $h$. Then,
\begin{flalign*}
 \mathbb{E}\left[\|V(t) - u(t) \|^2\right]^{1/2} = O(h;h \downarrow 0),\quad \text{ for any } t\geq 0.
\end{flalign*}
\end{theorem}

Our theoretical work ends with a stability analysis of stochastic Euler dynamics for a linear ODE of the form $u'=Au$, $u(0)=u_0$, where $A\in \mathbb{R}^{d\times d}$ is diagonalizable in $\mathbb{C}$. This contrasts with the previous stability analysis, in which the matrix $A$ is required to be symmetric negative definite. The theorem below derives conditions for the stepsize parameter $h$ and matrix $A$ such that the asymptotic behaviour of the stochastic Euler dynamics $(V(t))_{t\geq0}$ resembles the asymptotic behaviour of the true solution, and establishes a bound on its speed of convergence to stationarity. These conditions derive a stability domain with respect to $h$ and matrix $A$, which we compare with the forward Euler method in Section~\ref{sec: stability domain}.
\begin{theorem}\label{thm: StabilityThm}
    Let $A\in \mathbb{R}^{d\times d}$ be diagonalisable over $\mathbb{C}$, with eigenvalues $\lambda_{\ell}$, satisfying $\operatorname{Re}(\lambda_{\ell})<0$ for $\ell = 1,\ldots,d$. Let $(V(t),\overline{V}(t))_{t\geq 0}$ be the stochastic Euler dynamics corresponding to $u' = Au$,  $u(0)=u_0$. Let $h$ be chosen such that $-|h\lambda_{\ell}|^2/\operatorname{Re}(h\lambda_{\ell})<\frac{1}{2}$ and define $
\kappa_{\ell}= 
    ({1-(1+8\operatorname{Re}(h\lambda_{\ell}) +16|h\lambda_{\ell}|^2})^{1/2})/({2h})$  for $\ell = 1,\ldots,d$.
Then,
\begin{align*}
        \mathbb{E}[\|V(t)\|^2]+\mathbb{E}{\|V(t) - \overline{V}(t)\|^2}]\leq c\exp(-\kappa't)\|u_0\|^2
    \end{align*}
    where $\kappa' \in (0, \min_{1\leq\ell\leq d}  k_{\ell})$ and $c > 0$ is a constant.
\end{theorem}

In the subsequent sections, we prove the theorems stated above and establish the lemmas needed for their proofs. The paper is organised as follows: We begin with the strong convergence analysis in Section~\ref{Sec: Strong Convergence} and determine the local and global error bounds in Subsections~\ref{Sec: Local truncation error} and \ref{Sec: Global Convergence}, respectively. In Subsection~\ref{sec: globalconv counterexample} we justify the assumptions taken for the global convergence  proof by considering weakening the assumptions and demonstrating, through a counterexample, that the desired result no longer holds. We then study the stability of the stochastic Euler dynamics in Section \ref{Sec: Stability}, and obtain the linear stability domain in \ref{sec: stability domain}. We finish with numerical experiments in Section \ref{Section: Numerical experiments} and conclude our work in Section \ref{Sec: Conclusions}.
\section{Strong Convergence}\label{Sec: Strong Convergence}

We analyse the convergence of the stochastic Euler dynamics $(V(t))_{t\geq0}$ towards the underlying ODE solution $(u(t))_{t\geq 0}$ in the small stepsize limit $h\downarrow 0$. We begin by proving Theorem~\ref{thm: LocalConvThm}, which establishes a local convergence rate for the stochastic Euler dynamics, and then proceed to derive the global convergence rate stated in Theorem~\ref{thm:globalconv}. 

\subsection{Local truncation error}\label{Sec: Local truncation error}

We consider $\varepsilon>0$ to be small and aim to establish a convergence rate for $\mathbb{E}[\|V(\varepsilon) - u(\varepsilon)\|^2]^{1/2}$, in the limit as $\varepsilon \downarrow 0$. Substituting $h=\varepsilon$ such that the time point $\varepsilon$ and $h$ approach zero simultaneously, we obtain the desired convergence rate with respect to the stepsize parameter $h$. 

In this framework, we introduce a Poisson process $K(t)_{t\geq0}$ with rate $1/h$ on $[0,\infty)$ to keep track of the number of jumps of the stochastic Euler dynamics up to time $t$. Indeed, conditioned on the  process $K(\varepsilon) = k$, the stepsizes up to time $\varepsilon$ lie on a simplex $\{(h_1,\ldots,h_k): \sum_{i=1}^k h_i \leq \varepsilon\}$. A generalisation of a well known result about exponential distributions derives the distribution of the random stepsizes on the simplex to be uniform, see Lemma 3 in \cite{Latz2025} for the proof. We have the following: 
\begin{equation}
    \mathbb{P}((H_1,\ldots,H_k)\in C \mid K(t) = k) = \mathrm{Unif}(S_{k,t})(C)\qquad (k\in \mathbb{N}, t\geq 0),
    \label{eq: dist of stepsizes}
\end{equation}
where $S_{k,t} := \{(h_1,\ldots,h_k) \in [0,\infty)^k:h_1+\ldots+h_k \leq t\}$ is a k-dimensional simplex and $C$ is a measurable subset of the simplex in which the uniform distribution is defined.

To establish a bound on the local root mean square error of the stochastic Euler dynamics, we refer to the convergence analysis in \cite{Iserles2008}, where a recursive error bound is derived using Lipschitz continuity of the vector field $f$. In this case, we show that it is sufficient to assume that $f$ is locally Lipschitz continuous. This amounts to proving that the trajectories of the stochastic Euler dynamics up to  time $\varepsilon$ are guaranteed to lie inside a region where $f$ is Lipschitz continuous. We prove this result for a forward Euler approximation $\hat{u}(t)$, with stepsizes $(h_i)_{i=1}^k$, representing a realised trajectory of the stochastic Euler dynamics. Assuming that $t_k\leq\varepsilon < t_{k+1}$, the following lemma establishes that the approximation lies in a region where $f$ is Lipschitz continuous. 

\begin{lemma} Let $f:X\rightarrow X$ be locally Lipschitz continuous and let $\hat{u}_n$ denote the forward Euler approximation \eqref{eq: FwdEulerMthd} of the ODE $u'=f(u)$, $u(0)=u_0$. Then, for a sufficiently small $R>0$, the function $f$ is Lipschitz continuous on $B_R(u_0)$ with Lipschitz constant $L_{u_0,R}$. Let
    \begin{equation}
    \varepsilon < \frac{1}{L_{u_0,R}}\left(\left(\frac{RL_{u_0,R}}{\|f(u_0)\|} + 1\right)^{1/k} -1\right),
    \label{eq: BoundEpsilon}
    \end{equation}
    and let $k$ be such that $t_k<\varepsilon<t_{k+1}$. Then, $\hat{u}_n \in B_R(u_0)$ for every $0\leq n \leq k$.
    \label{lemma: LocalConvLemma}
\end{lemma}

\begin{proof} We prove that $\hat{u}_n \in B_R(u_0)$ for all $0\leq n\leq k$ by induction. Since $\hat{u}_0 = u_0$, the assertion holds for $n=0$. Suppose now that $\hat{u}_i\in B_R(u_0)$ for all $0\leq i\leq n$, where $n<k$. We use the forward Euler update and the Lipschitz continuity of $f$ on $B_R(u_0)$ to write

\begin{align*}
    \|\hat{u}_{n+1}-u_0\| & = \|\hat{u}_{n} - u_0 + h_{i+1}f(\hat{u}_n) - \varepsilon f(u_0) +\varepsilon f(u_0)\|\\
    &\leq (1+\varepsilon L_{u_0,R})\|\hat{u}_n-u_0\|+ \varepsilon \|f(u_0)\|.
\end{align*}
Iterating the above inequality, we obtain 

\begin{align*}
    \|\hat{u}_{n+1}-u_0\| &\leq \varepsilon \|f(u_0)\|\sum_{j=0}^n(1+\varepsilon L_{u_0,R})^j\\
    & = \frac{\|f(u_0)\|}{L_{u_0,R}} \left((1+\varepsilon L_{u_0,R})^{n+1} -1\right)< R.
\end{align*}
Thus, $\hat{u}_{n+1}\in B_R(u_0)$. As a result, we have proved  that all approximations up to time $t_k$ lie inside the region where $f$ is Lipschitz with Lipschitz constant $L_{u_0,R}$. 
\end{proof}

We are now in a position to estimate the local root mean square truncation error of $(V(t))_{t\geq 0}$ with respect to the ODE solution $(u(t))_{t\geq 0}$, for a locally Lipschitz function $f$.  We prove Theorem~\ref{thm: LocalConvThm} below, first deriving a bound for $\mathbb{E}[\|V(\varepsilon) - u(\varepsilon)\|^2]^{1/2}$ independent of $h$, followed by a substitution of  $\varepsilon = h$ to prove the desired order of convergence of $O(h^2,h\downarrow 0)$. This order of convergence is analogous to the local convergence rate of the deterministic forward Euler method. 

\begin{proof}[Proof of Theorem~\ref{thm: LocalConvThm}]

We replace $u(\varepsilon)$ by its first order Taylor approximation $u_0 + \varepsilon f(u_0)$, since 
\begin{equation*}
\|u(\varepsilon) - V(\varepsilon)\| \leq \|u_0 + \varepsilon f(u_0) - V(\varepsilon)\| + O(\varepsilon^2 ; \varepsilon \downarrow 0).
\end{equation*}
Our aim is to find an upper bound for $\|V(\varepsilon) -u_0 -\varepsilon f(u_0)\|$. At time $\varepsilon$, we assume that $k$ steps have occurred such that $\varepsilon \in [T_k, T_{k+1})$. Hence, conditioned on the process $K(\varepsilon)=k$, we can use the iterative sequence of the random timestep method to write
\begin{equation*}
V(\varepsilon) -  u_0 - \varepsilon f(u_0)= \sum_{i=1}^k H_i f(\widehat{V}_{i-1})  + (\varepsilon - T_k)f(\widehat{V}_k) -\varepsilon f(u_0).
\end{equation*}
We now add and subtract $ T_k f(u_0) = \sum_{i=1}^k H_i f(u_0)$, take the norms, and apply the triangle inequality to obtain
\begin{align*}
\|V(\varepsilon) -  u_0 - \varepsilon f(u_0)\| &\leq \|\sum_{i=1}^{k} H_i (f(\widehat{V}_{i-1})-f(u_0))\| + \|(\varepsilon - T_k)(f(\widehat{V}_k) - f(u_0))\|\\
&\leq T_k  \max_{i=1,\dots,k}\|f(\widehat{V}_{i-1})-f(u_0)\|+(\varepsilon - T_k)\|f(\widehat{V}_k) - f(u_0)\|.
\end{align*}
Taking  $\varepsilon > 0$ sufficiently small, Lemma \ref{lemma: LocalConvLemma} implies that $\widehat{V}_i\in B_R(u_0)$ for all $0\leq i\leq k$. This allows us to use the Lipschitz condition on both terms of the right hand side of the above inequality. Further we note that the bounds derived for $\|\widehat{V}_i -u_0\|$ are increasing with iteration index $i$, hence the bound derived for $i=k$ provides a bound for all $i=1,\ldots,k$. As a result, we can simplify the above to
\begin{equation*}
\begin{aligned}
\|V(\varepsilon) -  u_0 - \varepsilon f(u_0)\|  &\leq \varepsilon\|f(u_0)\|\left((1+\varepsilon L_{u_0,R})^{k} -1\right)
\\&=\varepsilon^2L_{u_0,R}\|f(u_0)\| +O(\varepsilon^3, \varepsilon \downarrow 0).
\end{aligned}
\end{equation*}
Taking the conditional expectation, we obtain 
\begin{align*}
\mathbb{E}[ \|V(\varepsilon) - u_0 -\varepsilon f(u_0)\|^2 |K(\varepsilon) = k ] &\leq \frac{k!}{\varepsilon^k}\int_{S_{k,\varepsilon}} \varepsilon^4L_{u_0,R}^2\|f(u_0)\|^2 d(h_1,\ldots,h_k)\\& = O(\varepsilon^4; \varepsilon \downarrow 0).
\end{align*}
Since the integral is independent of $h_1,\ldots,h_k$, integrating in the simplex derives its area equal to $\varepsilon^k/k!$. This eliminates the dependence on $k$ on the upper bound of the local root mean square truncation error. We now employ the law of total expectation to obtain
\begin{equation*}
\begin{aligned}
\mathbb{E}[\|V(\varepsilon) - u_0 -\varepsilon f(u_0)\|^2] &= \sum_{k=0}^\infty \mathbb{E}[\|V(\varepsilon) - u_0 - \varepsilon f(u_0)\| ^2 | K(\varepsilon) = k ]\mathbb{P}(K(\varepsilon)=k)\\
&=O(\varepsilon^4;\varepsilon \downarrow 0).
\end{aligned}
\end{equation*}
Taking the square root gives the desired result:
$$
\mathbb{E}[\|V(\varepsilon) - u_0 -\varepsilon f(u_0)\|^2]^{1/2} = O(\varepsilon^2;\varepsilon \downarrow 0).
$$
To prove the result of the theorem, we note that the bound on the conditional root mean square error is independent of $h$, hence we can substitute $\varepsilon = h$ above to show first order convergence.
\end{proof}
\subsection{Global Convergence}\label{Sec: Global Convergence}

We now explore how the errors accumulate up to a fixed time $t$ as the stepsize parameter $h\downarrow 0$, and prove the global convergence rate established in Theorem~\ref{thm:globalconv}.  We proceed in a similar manner as above, conditioning on the Poisson process $K(t) = k$ such that $\sum_{i=1}^k H_i \leq t$. Assuming $f$ is continuously differentiable, we write the truncated Taylor expansion of the true solution as 
\begin{equation*}
u(t) =  u(T_k) + (t- T_k) f(u(T_k)) + \frac{(t-T_k)^2}{2!}u''(\epsilon_k), 
\end{equation*}
for some $\epsilon_k \in (T_k, t)$. Assuming $f$ is also globally Lipschitz continuous, with Lipschitz constant $L$, we can use the Lipschitz condition to derive a bound that compares the approximation of the random timestep method with the truncated path of the exact solution. We derive 
\begin{equation}
\|V(t) - u(t)\| \leq (1+L(t-T_k))\|\widehat{V}_k - u(T_k)\| + \frac{(t-T_k)^2}{2!}\|u''(\epsilon_k)\|.
\label{eq: Bound for error at t}
\end{equation}
We proceed to compute a bound for $\|\widehat{V}_k - u(T_k)\|$. In Lemma~\ref{lemma: globalconvlemma} we consider a forward Euler trajectory with a sequence of stepsizes $(h_i)_{i=1}^k$, which represents an arbitrary trajectory of the stochastic Euler dynamics. We adapt the proof of convergence of the forward Euler method presented in  \cite{Iserles2008}, and by deriving a recursive error bound, we establish a bound for the error at time $t_k$. In this case, the bound is dependent on all stepsizes $(h_i)_{i=1}^k$. 

\begin{lemma}\label{lemma: globalconvlemma} Let $\hat{u}_n$ denote the forward Euler approximation \eqref{eq: FwdEulerMthd} to the ODE $u'=f(u)$, $u(0)=u_0$, with globally Lipschitz and continuously differentiable $f$.
       Then,
\begin{equation*}
\|\hat{u}_n - u(t_n)\| \leq \sum_{i=1}^{n-1}\|r_i\|\prod_{j=i+1}^n(1+Lh_j) +\|r_n\|, \qquad 1\leq n\leq k,
\end{equation*}
where, for each $i=1,\ldots,n$,
$r_i = h_i^2u''(\epsilon_i)/2$ for some $ \epsilon_i \in (t_{i-1}, t_{i})$ and $r_i$
is the remainder of the Taylor expansion of $u(t_i)$ centred at $t_{i-1}.$
\end{lemma}
\begin{proof}
The claim is proved by induction on $n$. Substituting $n=1$, we write the approximation in terms of the iterative step as $\hat{u}_1 = u_0 + h_1 f(u_0)$. The Taylor expansion of the true solution $u(t)$ about $t=0$ is given by 
\begin{equation*}
u(t_1) = u_0 + h_1f(u_0) + \frac{h_1^2}{2}u''(\epsilon_1),
\end{equation*}
where $\epsilon_1 \in(0,t_1)$. Taking the norm of $\hat{u}_1 - u(t_1)$, we obtain
\begin{equation*}
\begin{aligned}
 \|\hat{u}_1 - u(t_1)\| &= \frac{h_1^2}{2}\|u''(\epsilon_1)\|=\|r_1\|,   
 \end{aligned}
\end{equation*}
which satisfies our claim. We proceed by assuming the claim is true for $n$ and prove it to be true for $n+1 \leq k$. Taking the norm of the difference between the approximation $\hat{u}_{n+1}$ and Taylor expansion of $u(t_{n+1})$ about $t_n$, we use the Lipschitz condition to derive a recursive bound as such: 
\begin{equation*}
\|\hat{u}_{n+1} - u(t_{n+1})\| \leq (1+ Lh_{n+1}) \|\hat{u}_n - u(t_n)\| + \|r_{n+1}\|.
\end{equation*}
Substituting our claim into the above advances the inductive argument from $n$ to $n+1$, and proves the statement of the lemma to be true. 
\end{proof}
To apply this lemma to prove Theorem~\ref{thm:globalconv}, we need to consider the conditional distribution of the random stepsizes.
We previously defined the distribution of the random stepsizes conditioned on the process $K(t) = k$ in \eqref{eq: dist of stepsizes}. Letting $h^*_{k+1} = t - (h_1 + \ldots+h_k)$, we observe that the vector $(h_1,\ldots,h_k,h_{k+1}^*)$ lies on a $k$ dimensional simplex in a $k+1$ dimensional space. Hence we note that the joint density is equivalent to
\begin{equation*}
p_{H_1,\ldots,H_k,H_{k+1}^*|K(t) = k}(h_1,\ldots,h_k,h_{k+1}^*) = \frac{k!}{t^k}\mathbf{1}[h_1+\ldots+h_k + h^*_{k+1} = t],
\end{equation*}
which is the probability density function of Dirichlet$(1,\ldots,1)$ with variables scaled by $t$,  see \cite{DirichletDist} for details. We have that
\begin{equation*}
\mathbb{P}\left(\left(\frac{H_1}{t},\ldots,\frac{H_k}{t}, \frac{H_{k+1}^*}{t}\right)\in D  \mid K(t) = k\right) = \mathrm{Dir}(1,\ldots,1)(D),
\end{equation*}
where $D$ is a measurable subset of the simplex on which the Dirichlet distribution is defined. The following lemma uses the product moments of Dirichlet distributed random variables to derive the expectation of a finite product of random stepsizes, each raised to a finite power, with respect to the stepsize parameter $h$. This allows us to pose an order of convergence in terms of $h$, motivating our approach in the global convergence proof.

\begin{lemma}\label{Lemma dirichlet}
    Suppose that we have a Poisson process $K(t)$ with rate of $1/h$, and let $H_1,\ldots,H_k$ denote the random stepsizes up to time $t$ and $H_{k+1}^* = t-\sum_{i=1}^kH_i$. Moreover, 
    let $\beta_i < \infty$ be an integer. Then,
    \begin{equation*}
\mathbb{E}\left[\prod_{i=1}^n\mathbf{H}_i^{\beta_i}\right] = G h^{B_n}\mathbb{P}[K(t) \geq B_n] = O(h^{B_n} ,h\downarrow 0),
    \end{equation*}
where $n\leq k+1$, $\mathbf{H}= (H_1,\ldots,H_k,H_{k+1}^*)$, $G = \prod_{i=1}^n\Gamma (1+\beta_i)<\infty$, and $B_n = \sum_{i=1}^n \beta_i$.
\end{lemma}
\begin{proof}
We proceed by using the law of total expectation to write 
\begin{equation}
\begin{aligned}
\mathbb{E}\left[\prod_{i=1}^n\mathbf{H}_i^{\beta_i}\right] &= \sum_{k=0}^\infty \mathbb{E}\left[\prod_{i=1}^n\mathbf{H}_i^{\beta_i} \mid  K(t) = k\right]\mathbb{P}[K(t) =k].
\label{eq: product moment dirichlet}
\end{aligned}
\end{equation}
Normalising $\mathbf{H}$ by $t$, we use the formula for the product moments of Dirichlet distributed random variables to obtain
\begin{align*}
\mathbb{E}\left[\prod_{i=1}^{n} \mathbf{H}_i^{\beta_i}\mid K(t) = k\right] &=t^{\sum_{i=1}^{n}\beta_i }\mathbb{E}\left[\prod_{i=1}^{n} \left(\frac{\mathbf{H}_i}{t}\right)^{\beta_i}\mid K(t)= k\right] 
\\&=\frac{k!t^{\sum_{i=1}^{n}\beta_i }}{\Gamma(k +1+\sum_{i=1}^{n}\beta_i )}\prod_{i=1}^{n} \Gamma(1+\beta_i).
\end{align*}
Substituting this into \eqref{eq: product moment dirichlet}, we define $B_n = \sum_{i=1}^n \beta_i$ and $G = \prod_{i=1}^n\Gamma (1+\beta_i)$, and rearrange terms to extract a factor $h^{B_n}$, such that
\begin{align*}
\mathbb{E}\left[\prod_{i=1}^n\mathbf{H}_i^{\beta_i}\right]&=G\sum_{k=0}^{\infty}\frac{k!t^{B_n}}{(k +B_n)!}\frac{1}{k!}\left(\frac{t}{h}\right)^k \exp\left(-\frac{t}{h}\right)\\
&=Gh^{B_n} \sum_{k=0}^\infty \frac{1}{(k+B_n)!}\left(\frac{t}{h}\right)^{k+B_n}\exp\left(-\frac{t}{h}\right)\\
&= G h^{B_n}  \sum_{j=B_n}^\infty \frac{1}{j!}\left(\frac{t}{h}\right)^{j}\exp\left(-\frac{t}{h}\right)= G h^{B_n}\mathbb{P}[K(t) \geq B_n]. \end{align*} 
\end{proof}  

Equipped with the results above, we proceed with the proof of Theorem \ref{thm:globalconv}, deriving the global convergence rate of the stochastic Euler dynamics. 

\begin{proof}[Proof of Theorem~\ref{thm:globalconv}] Let $H^*_{k+1}=t - T_k$, and express the bound for the error of the stochastic Euler dynamics in \eqref{eq: Bound for error at t} as 

\begin{equation*}
\|V(t) - u(t)\| \leq (1+LH_{k+1}^*)\|\widehat{V}_k - u(T_k)\| + \frac{(H_{k+1}^*)^2}{2!}\|u''(\epsilon_k)\|,
\end{equation*}
where $L$ is the Lipschitz constant of the function $f$. 

We now substitute the bound on $\|\widehat{V}_k - u(T_k)\|$ derived in Lemma \ref{lemma: globalconvlemma} to obtain 
\begin{equation*}
\|V(t) - u(t)\| \leq (1+LH_{k+1}^*)\left(\sum_{i=1}^{k-1}\|R_i\|\prod_{j=i+1}^k(1+LH_j) +\|R_k\|\right) + \|R_{k+1}\|,
\end{equation*}
where for each $i=1,\ldots,k$,
$R_i = H_i^2u''(\epsilon_i)/2$ for some $\varepsilon_i \in (T_{i-1}, T_{i})$.

To determine an upper bound for $\mathbb{E}[\|V(t) - u(t)\|^2]$, we must evaluate the moments of the products of $H_i$ of the form $\mathbb{E}\left[\prod_{i=1}^n\mathbf{H}_i^{\beta_i}\right]$, where $\beta_i<\infty$ is a constant for $1\leq n \leq k+1$. By Lemma \ref{Lemma dirichlet}, the order of convergence is determined by the smallest $B_n = \sum_{i=1}^n\beta_i$. As we take the square of the above inequality, we note that the terms contributing to the order of convergence are $k+1$ terms of the form $H_i^2$ and $k(k+1)$ terms of the form $H_i^2H_j^2$ for $i\neq j$. Assuming $\sup_{0<s<t} \|u''(s)\|\leq c$ for a positive constant $c$, we have 
 \begin{equation*} 
     \begin{aligned}
\mathbb{E}[\|V(t)-u(t)\|^2] &\leq \mathbb{E}\left[\frac{c^2}{4}k(k+1)H_i^2H_j^2\right] + \mathbb{E}\left[\frac{c^2}{4}(k+1)H_i^4\right]\\& =c^2\sum_{k=0}^\infty [k(k+1) + 6(k+1)]\frac{t^4}{(k+4)!}\left(\frac{t}{h}\right)^k \exp\left(-\frac{t}{h}\right)\\
&= h^2t^2\sum_{k=0}^\infty \frac{1}{(k+2)!}\left(\frac{t}{h}\right)^{k+2} \exp\left(-\frac{t}{h}\right)\\&\quad-6h^4\sum_{k=0}^{\infty} \frac{1}{(k+4)!}\left(\frac{t}{h}\right)^{k+4} \exp\left(-\frac{t}{h}\right)\\
&= h^2t^2\mathbb{P}[K(t) \geq 2] -6h^4\mathbb{P}[K(t) \geq 4 ]\\
&= O(h^2, h\downarrow 0).
\end{aligned}
\end{equation*}

Taking the square root, we arrive at the desired order of convergence.
\end{proof}

\subsection{Local Lipschitz continuity: A counterexample}\label{sec: globalconv counterexample}

In the previous sections, local convergence was established under the assumption that the vector field is locally Lipschitz continuous, while global convergence was proved under the stronger assumption of global Lipschitz continuity. It is natural to ask whether global convergence can still be guaranteed when the vector field $f$ is only locally Lipschitz continuous. 

In this section, we consider the logistic ODE with locally Lipschitz vector field $f(u)=u(1-u)$, and initial condition $u_0 \in (0,1)$, and show that there is a non-zero probability that the error from the random timestep method grows unboundedly. This would suggest that we cannot prove global convergence for this ODE.  

The logistic ODE has an analytical solution given by 
\begin{equation}
    u(t) = \frac{u_0e^t}{1+u_0(e^t-1)} \qquad t>0,
    \label{eq: Logistic exact solution}
\end{equation}
and has two equilibrium points, a stable point at $u=1$ and an unstable point at $u=0$. Given our initial condition lies between these two equilibrium points, the exact solution converges to the stable point $u=1$. Restricting the stepsizes of the forward Euler method, the deterministic approximation would also have the same asymptotic behaviour. However, with random stepsizes, we cannot restrict individual stepsizes. As a consequence, we can show that there is a non-zero probability that our approximation ends up in the negative region where the solution diverges to $-\infty$.

To get a lower bound on the probability of a trajectory diverging, we compute the probability that after two random stepsizes, our approximation lies in the negative region. Using the Markov property and the law of total probability we can write 
\begin{equation}\mathbb{P}\left(\widehat{V}_2<0\mid u_0\right)=
    \int_{-\infty}^{\infty} \mathbb{P}\left(\widehat{V}_2<0 \mid\hat{v}_1\right) p\left(\hat{v}_1\mid u_0\right) d\hat{v}_1,
    \label{eq:1}
\end{equation}
where $p(\hat{v}_1\mid u_0 )$ is the conditional density of $\widehat{V}_1$ given the initial condition $u_0$. To determine this, we employ the univariate transformation method and find that 

\begin{equation*}
  p(\hat{v}_1\mid u_0) = \begin{cases}  \frac{1}{h} \mathrm{exp}\left(-\frac{\hat{v}_1-u_0}{hu_0(1-u_0)}\right)\frac{1}{u_0(1-u_0)} & \hat{v}_1>u_0\\
  0 &\hat{v}_1\leq u_0
\end{cases}.
\end{equation*} 
Now given $\widehat{V}_1= \hat{v}_1$, we have that $\widehat{V}_2$ is dependent on the random stepsize $H_2 \sim \mathrm{Exp}(1/h)$. Since $0<u_0<\hat{v}_1$ with probability $1$, we consider the cases where $0<\hat{v}_1<1$ and $\hat{v}_1>1$ separately. We find that $\mathbb{P}(\widehat{V}_2<0\mid 0<\hat{v}_1<1)=0$ and 
\begin{equation*}
\mathbb{P}(\widehat{V}_2<0\mid \hat{v}_1>1) = \mathbb{P}\left(H_2> \frac{1}{\hat{v}_1-1}\right)=\mathrm{exp}\left(-\frac{1}{h(\hat{v}_1-1)}\right).
\end{equation*}
Substituting this into \eqref{eq:1}, we obtain 
\begin{equation*}
\begin{aligned}
    \mathbb{P}(\widehat{V}_2<0\mid u_0) =\int_{1}^{\infty}  \frac{1}{hu_0(1-u_0)} \mathrm{exp}\left(-\frac{\hat{v}_1-u_0}{hu_0(1-u_0)} - \frac{1}{h(\hat{v}_1-1)}\right)d\hat{v}_1. 
    \end{aligned}
\end{equation*}
We can simplify the above integral in terms of a modified Bessel function of the second kind, $K_1$, as defined in \cite{Bessel}. This can be seen by making the substitution $t=\hat{v}_1 -1$ in the above integral. We obtain the following:

\begin{equation*}
    \mathbb{P}(\widehat{V}_2<0\mid  u_0) =\frac{2}{h\sqrt{u_0(1-u_0)}}\mathrm{exp}\left(\frac{-1}{hu_0}\right)K_1\left(\frac{2}{h\sqrt{u_0(1-u_0)}}\right).
\end{equation*}
 Note that  $K_1(v)>0$ for all $v>0$, see  \cite{HandbookFUnctions} for properties of $K_1$. Hence we can see that the above is positive for all $h>0$ and $0<u_0<1$. Further, we can use the asymptotic expansion of $K_1(v)$ to obtain the limit as $h\downarrow 0$. The leading order asymptotic behaviour is given by
\begin{equation*}
    K_1(v) \sim\sqrt{\frac{\pi}{2v}} \mathrm{exp}(-v).
\end{equation*} 
From this, we derive
\begin{equation*}
    \lim_{h\downarrow 0}\mathbb{P}(\widehat{V}_2<0\mid u_0) =\lim_{h\downarrow 0} \sqrt{\frac{\pi}{h}}\frac{1}{(u_0(1-u_0))^{1/4}}\mathrm{exp}\left(-\frac{1}{hu_0} -\frac{2}{h\sqrt{u_0(1-u_0)}} \right)=0.
\end{equation*}
Hence, as we take the limit $h\downarrow 0$, the probability of ending up in the negative region after two random timesteps falls to zero. Nonetheless, for any value of $h>0$, we have that the approximation diverges from the exact solution with non-zero probability. Although this does not guarantee a lack of convergence for all ODEs with a non-globally Lipschitz vector field, this example highlights the problems that may arise when $f$ is assumed to be only locally Lipschitz in the proof of global convergence. In particular, it shows how for certain ODEs with a locally Lipschitz vector field that  possess both stable and unstable equilibria, random stepsize perturbations can cause the numerical trajectory, with positive probability, to leave the neighbourhood of the stable equilibrium and enter a region in which the dynamics cause the trajectory to deviate from the exact solution.

\section{Stability}\label{Sec: Stability}
The purpose of this section is to prove stability of the stochastic Euler dynamics for ODEs of the form $u'=Au$, $u(0)=u_0$, where $A\in \mathbb{R}^{d \times d}$ is diagonalisable in $\mathbb{C}$. In this context, the aim is to show that the asymptotic behaviour of $(V(t))_{t\geq 0}$, for certain $h>0$, resembles the asymptotic behaviour of $(u(t))_{t\geq0}$. We study the Foster--Lyapunov criteria for the stochastic Euler dynamics, and begin by considering the linear ODE 
\begin{equation}
    u'=\hat{A}u, \quad u(0) = u_0,
    \label{eq: LinearJordanODE}
\end{equation}
where
\begin{equation*}
\hat{A} = 
\begin{pmatrix}
    -\alpha &  -\beta\\
    \beta& -\alpha
\end{pmatrix},
\end{equation*}
and $\alpha,\beta \in \mathbb{R}^+$. We later use this result to extend the stability analysis to higher dimensional ODEs.

First we need to find a Lyapunov function, $F$, satisfying $\mathscr{A}_hF\leq -\kappa F$ for a constant $\kappa>0$. This will allows us to show that $\mathbb{E} [F(V(t),\overline{V}(t))]\leq\exp(-\kappa t)$. We consider a Lyapunov function with the following structure:
\begin{equation}
F(v, \bar{v}) := c_1\|v\|^2  +  c_2\|v-\bar{v}\|^2
\hspace{10mm} (v, \bar{v}\in X),
\end{equation}
with some constants $c_1,c_2\geq0$. We present the results related to the linear ODE \eqref{eq: LinearJordanODE} in Lemma \ref{lemma: Lyapunov bound}. In Theorem \ref{thm: StabilityThm}, we extend the results to higher dimensional ODEs.

\begin{lemma}\label{lemma: Lyapunov bound}
Let $\mathscr{A}_h$ be the infinitesimal generator of the stochastic Euler dynamics $(V(t),\overline{V}(t))_{t\geq 0}$ corresponding to the ODE $u' = \hat{A}u$, $u(0) = u_0$, where 
\begin{equation*}
\hat{A} = 
\begin{pmatrix}
    -\alpha &  -\beta\\
    \beta& -\alpha
\end{pmatrix}
\end{equation*}
and $\alpha, \beta \in \mathbb{R}_+$. Let $F$ be the Lyapunov function introduced above, and let $h$ be chosen such that $h(\alpha^2+\beta^2)/\alpha <1/2$. Then,
\begin{align}
        \mathscr{A}_h F(v,\bar{v}) \leq -\kappa F(v,\bar{v}) \quad (v,\bar{v}\in X),
        \label{eq: Al < -kL}
    \end{align}
    with $ \kappa\leq(1-\sqrt{1-8\alpha h +16(\alpha^2 + \beta^2)h^2})/(2h)$, and $ c_1 = c_2 = 1$.
\end{lemma}
\begin{proof}
    
As established in \cite{Latz2025}, the Lyapunov function $F$ is in the domain of $\mathscr{A}_h$, and we can proceed to show that there exists a $\kappa>0$ such that the Lyapunov bound \eqref{eq: Al < -kL} is satisfied. When computing the action of the generator $\mathscr{A}_h$ with respect to the Lyapunov function $F$, we obtain

\begin{equation*}
    \begin{aligned}
    \mathscr{A}_h F(v,\bar{v}) &= \langle 2v + 2c_2(v-\bar{v}), \hat{A}\bar{v}\rangle -\frac{c_2}{h}\|v-\bar{v}\|^2\\
    &=-\frac{c_2}{h}v^Tv + v^T\left(\frac{c_2}{h}+(1+c_2)\hat{A}\right)\bar{v} + \bar{v}^T\left(\frac{c_2}{h}+(1+c_2)\hat{A}^T\right)v \\
    & \qquad- \bar{v}^T\left(\frac{c_2}{h}+c_2(\hat{A}+\hat{A}^T)\right)\bar{v},
    \end{aligned}
\end{equation*}
where we set $c_1=1$. The idea is to write $F$ and $\mathscr{A}_h F$ in block matrix form, such that for $V = (v, \bar{v})^T$, we have $F(v, \bar{v}) = V^TPV$ and $\mathscr{A}_h F(v,\bar{v}) = V^TQV$, where $P$ and $Q$ are the block matrices
\begin{align*}
P = \begin{pmatrix}
    (1+c_2)I& -c_2I\\
    -c_2I&  c_2I
\end{pmatrix},
\quad\text{and}\quad Q=
\begin{pmatrix}
    -\frac{c_2}{h}I&  (1+c_2)\hat{A} +\frac{c_2}{h}I\\
    \hat{A}^T(1+c_2) + \frac{c_2}{h}I& -\frac{c_2}{h}I-c_2(\hat{A} + \hat{A}^T)
\end{pmatrix},
\end{align*}
where $I\in\mathbb{R}^{2\times 2}$ is the identity matrix. Then, finding a $\kappa$ such that the inequality $\mathscr{A}_hF\leq -\kappa F$ is satisfied, is equivalent to finding a $\kappa$ such that the block matrix $-\kappa P-Q$ is positive semidefinite. We define $M = -\kappa P-Q$ and write
\begin{equation*}
    M = 
\begin{pmatrix}
    M_{11} &M_{12}\\
    M_{21} & M_{22} 
\end{pmatrix}\label{eq:M matrix},
\end{equation*}
where 
\begin{align*}
    M_{11} &= -\kappa(1+c_2)I+\frac{c_2}{h}I, \\
    M_{12}& = -\left(\frac{1}{h} -\kappa\right)c_2I-(1+c_2)\hat{A},\\
    M_{21}& = -\left(\frac{1}{h} -\kappa \right)c_2I-(1+c_2)\hat{A}^T, \\
    M_{22}&=\left(\frac{1}{h}-\kappa \right)c_2I +c_2(\hat{A} + \hat{A}^T).
\end{align*}

From the above, we note that block matrix M is symmetric since $M_{21}^T = M_{12}$. To find constants $\kappa$ and $c_2$ such that block matrix $M$ is positive semidefinite, we refer to Theorem 7.7.6 in \cite{MatrixAnalysis}, which simplifies the problem into two conditions. Indeed, it implies that to prove that  matrix $M$ is positive semidefinite, it suffices to show that $M_{11}$ is positive definite and that the Schur complement $M_{22}-M_{21}M_{11}
^{-1}M_{12}$ is positive semidefinite. Since the matrix $M_{11}$ is a scalar multiple of the identity matrix, the first of these conditions implies that $c_2>0$ and 
\begin{equation}
    \kappa< \frac{c_2}{h(1+c_2)}.
    \label{eq: first kappa cond}
\end{equation}
We can also see that $M_{22}$ must be positive semidefinite, yielding the condition 
\begin{equation}
    \kappa\leq\frac{1-2\alpha h}{h}.
    \label{eq: second kappa cond}
\end{equation}
We note that the form of matrix $\hat{A}$ is such that both $\hat{A}+\hat{A}^T$ and $\hat{A}^T\hat{A}$ are scalar multiples of the identity matrix. As a result, the condition regarding the Schur complement of the matrix is reduced to the following inequality, rewritten as a quadratic with respect to $c_2$:
\begin{equation}
c_2^2h^2(\alpha^2 + \beta^2) + c_2\left(2h^2(\alpha^2+\beta^2) -2\alpha h + \kappa h\left(1-\kappa h\right)\right) + h^2(\
\alpha^2+\beta^2) \leq 0.
\label{eq:ineq c_2}
\end{equation}
Observing the shape induced by the above quadratic, we note that for there to be a positive root, two conditions must be satisfied. First, the discriminant must be non-negative, i.e.
\begin{align*}
    \left(2\alpha h - \kappa h(1- \kappa h)\right) \left(2\alpha h - \kappa h(1- \kappa h) -4h^2(\alpha^2 + \beta^2)\right) \geq 0.
\end{align*}
Second, at $c_2=0$, the derivative must be negative, implying that 
\begin{equation*}
    2h^2(\alpha^2+\beta^2) -2\alpha h + \kappa h\left(1-\kappa h\right)<0.
\end{equation*}
To satisfy both of these conditions, it suffices to find $\kappa$ such that 
\begin{equation}
    2\alpha h - \kappa h(1- \kappa h) -4h^2(\alpha^2 + \beta^2) \geq 0.
\label{eq: kappa quadratic}
\end{equation}
Rewriting the above as a quadratic with respect to $\kappa$, we find the region satisfying both \eqref{eq: second kappa cond} and \eqref{eq: kappa quadratic} to be 
\begin{align}
\kappa \leq \frac{1-\sqrt{1-8\alpha h +16(\alpha^2 + \beta^2)h^2}}{2h}.
\label{eq: final kappa cond}
\end{align}
 We observe that $c_2=1$ satisfies the inequality \eqref{eq:ineq c_2} by substitution. In this case, the upper bound in \eqref{eq: final kappa cond} is stricter than \eqref{eq: first kappa cond}. This bound is positive given the following condition on $h$: 
\begin{align*}
    \frac{h ^2(\alpha^2 + \beta^2)}{h\alpha }<\frac{1}{2}.
\end{align*}
\end{proof}

\begin{remark}\label{remark: Stability}
Let $\beta = 0$. Then, given $\alpha h<1/2$, Lemma \ref{lemma: Lyapunov bound} derives the same condition for $\kappa$ as obtained in \cite{LatzCorrection} for the  linear ODE  $u'=-\alpha u$, $u(0)=u_0$. 
\end{remark}

Based on Lemma \ref{lemma: Lyapunov bound} and the above remark, we can study the stability of higher dimensional ODEs, $u'=Au$, $u(0)=u_0$, in the case that $A\in \mathbb{R}^{d\times d}$ is diagonalisable over $\mathbb{C}$. We prove Theorem~\ref{thm: StabilityThm} below.

\begin{proof}[Proof of Theorem~\ref{thm: StabilityThm}]

Since matrix $A\in \mathbb{R}^{d\times d}$ is diagonalisable over $\mathbb{C}$, there is a similarity transform $A = S^{-1}JS$, where $S$ is a real non-singular matrix, and $J$ is the real Jordan form of matrix $A$, see \cite{MatrixAnalysis} for details. In this case,  $J = \text{diag}\{\lambda_1,\ldots,\lambda_p,C_1,\ldots,C_q\}$, with $p+2q=d$, where $\lambda_1,\ldots,\lambda_p$ are the real eigenvalues of $A$, and each $C_j$ is a $2\times 2$ block matrix representing a complex conjugate pair of eigenvalues. Writing each complex conjugate pair as $-\alpha_j \pm i\beta_j$ we derive 
\begin{equation*}
    C_j = \begin{pmatrix}
        -\alpha_j &-\beta_j \\
        \beta_j & -\alpha_j 
    \end{pmatrix}\quad j=1,\ldots,q,
\end{equation*}
which is a matrix with the same structure as $\hat{A}$ defined in Lemma \ref{lemma: Lyapunov bound}. This motivates a suitable change of coordinates, under which the matrix $A$ is transformed to $J$, so that we can use the results from Lemma \ref{lemma: Lyapunov bound} to find $\kappa>0$ such that the Lyapunov bound $\mathscr{A}_hF\leq -\kappa F$ is satisfied. 

We denote $\bar{u} =S u$ to obtain an ODE system $\bar{u}'=J\bar{u}$ with initial condition $\bar{u}(0) =\bar{u}_0 = Su_0$. We let $(V(t), \overline{V}(t))_{t\geq0}$, and $(W(t), \overline{W}(t))_{t\geq0}$ denote the stochastic Euler dynamics corresponding to the original, and transformed systems, respectively. Considering the same Lyapunov function as defined in Lemma \ref{lemma: Lyapunov bound}, we proceed to show that the Lyapunov bound is satisfied by defining a block matrix $M$, as in the proof of the lemma,  with respect to the real Jordan matrix $J$ for the transformed stochastic Euler dynamics $(W(t), \overline{W}(t))_{t\geq0}$.

To find $\kappa$, we must compute the Schur complement as before, and show it to be positive semidefinite. We observe that $J^TJ$ and $J^T+J$ are diagonal matrices, hence our analysis is reduced to finding a $\kappa$ that satisfies $d$ inequalities, corresponding to the positivity of the $d$ diagonal elements of the matrix representing the Schur complement. We refer to Lemma \ref{lemma: Lyapunov bound} and Remark \ref{remark: Stability} to infer that given 
\begin{equation*}
    -\frac{|h\lambda_\ell|^2}{\mathrm{Re}(h\lambda_{\ell})}<\frac{1}{2}
\end{equation*}
is satisfied for all eigenvalues $\lambda_\ell$ for $\ell =1,\ldots,d$, we obtain $\kappa' \in (0, \min_{1\leq\ell\leq d \kappa_\ell})$ where 
 \begin{equation*}
\kappa_{\ell}= 
    \frac{{1-\sqrt{1+8\operatorname{Re}(h\lambda_{\ell}) +16|h\lambda_{\ell}|^2}}}{2h}\quad \ell=1,\ldots,d.
\end{equation*}
The result guarantees a positive semidefinite Schur complement, proving $\mathscr{A}_hF\leq -\kappa'F$. From this, we refer to Theorem 1.1 in \cite{Meyn&Tweedie} to obtain 
\begin{align*}
    \mathbb{E}[\|W(t)\|^2 + \|W(t)-\overline{W}(t)\|^2]\leq -\kappa'\int_0^t \mathbb{E}[\|W(s)\|^2 + \|W(s)-\overline{W}(s)\|]ds +  \|\bar{u}_0\|^2.
\end{align*}
Applying Grönwall's inequality, we find
\begin{align*}
    \mathbb{E}[\|W(t)\|^2 + \|W(t)-\overline{W}(t)\|^2]\leq \exp(-\kappa 't)\|\bar{u}_0\|^2.
\end{align*} 
Substituting in our coordinate transformation, we have that
\begin{align*}
    \mathbb{E}[\|SV(t)\|^2 + \|S(V(t)-\overline{V}(t))\|^2]\leq \mathrm{exp}(-\kappa ' t)\|Su_0\|^2.
\end{align*}
Now, noting that $\|SV(t)\|^2 = V(t)^TS^TSV(t)$, we refer to \cite[Theorem 4.2.2 (Rayleigh Ritz)]{MatrixAnalysis}, to obtain
$$
\lambda_{\min}(S^TS)  \|V(t)\|^2\leq \|SV(t)\|^2\leq \lambda_{\max}(S^TS)\|V(t)\|^2,
$$ 
since $S^TS$ is a symmetric positive definite matrix. Then,
\begin{align*}
    \mathbb{E}[\|V(t)\|^2 + \|V(t)-\overline{V}(t)\|^2]\leq \frac{\lambda_{\max}(S^TS)}{\lambda_{\min}(S^TS)}\exp(-\kappa 't)\|u_0\|^2,
\end{align*}
deriving the result of the theorem with $c=\frac{\lambda_{\max}(S^TS)}{\lambda_{\min}(S^TS)}$. 
\end{proof}

\subsection{Stability domain}\label{sec: stability domain}

Consider the linear ODE $u'=Au$, $u(0)=u_0$, where $A\in \mathbb{R}^{d\times d}$, and let $\lambda_\ell$ denote the the eigenvalues of $A$ for $\ell = 1,...,d$, counting algebraic multiplicity. We now consider the \emph{linear stability domain} $\mathscr{D}_{SED}$ of the stochastic Euler dynamics. This is the set of all 
$\lambda_\ell h \in \mathbb{C}$ such that the asymptotic behaviour of the stochastic Euler dynamics $(V(t))_{t\geq0}$ resembles the asymptotic behaviour of $(u(t))_{t\geq0}$.  

\begin{figure}[H]
    \centering
\includegraphics[width=1.0\textwidth]{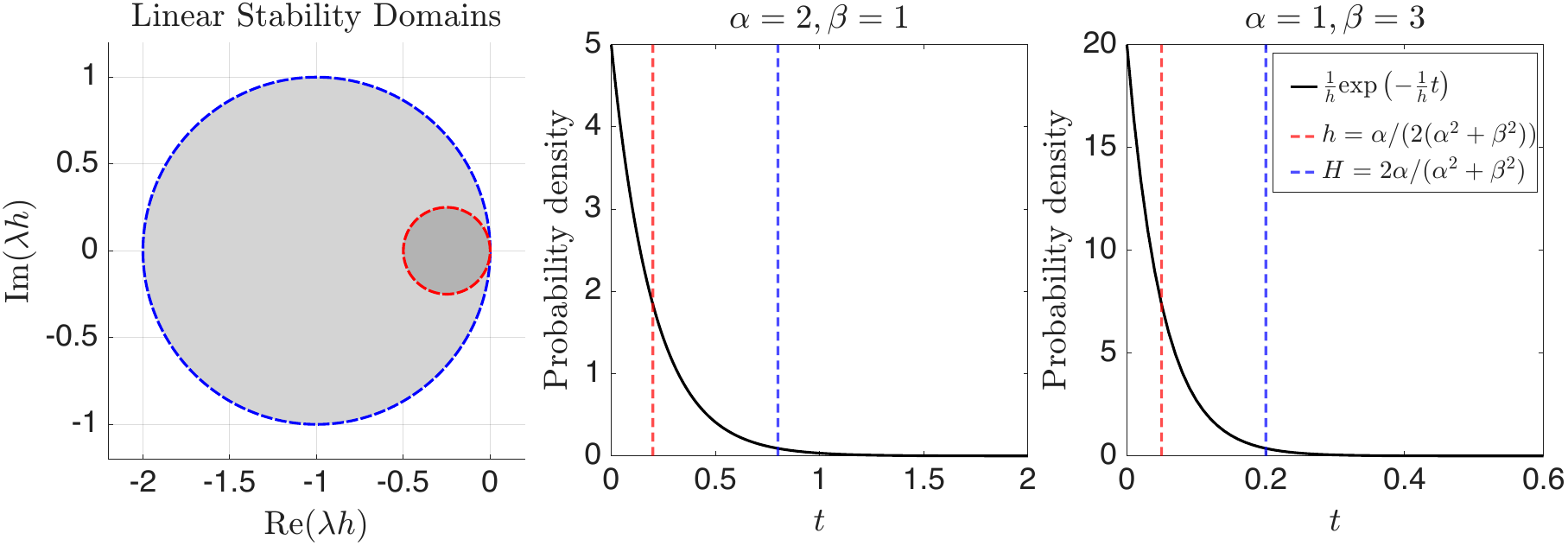} 
    \caption{Linear stability domains of the random timestep method, $\mathscr{D}_{\text{SED}}$ and deterministic forward Euler method, $\mathscr{D}_{\text{Euler}}$, applied to the linear ODE $u'=Au$ where $A\in \mathbb{R}^{d\times d}$ and $\lambda$ denotes the eigenvalues of $A$. The light grey region represents $\mathscr{D}_{\text{Euler}}$, which is dependent on the stepsize $h$, whereas the dark grey region represents $\mathscr{D}_{\text{SED}}$, with $h$ denoting the mean stepsize. For real eigenvalues, the region of stability lies along $\mathrm{Im}(\lambda h)=0$. For a complex pair of eigenvalues,  $\lambda =\alpha \pm i\beta$, we show the probability density of exponentially distributed stepsizes with mean $h$, chosen such that the mean stepsize lies on the boundary of $\mathscr{D}_{\text{SED}}$ (red). We also indicate the point at which the random stepsize $H$ reaches the boundary of $\mathscr{D}_{\text{Euler}}$ (blue), showing the proportion of sampled stepsizes that lie within the deterministic stability region.} 
    \label{fig: StabilityRegion}
\end{figure}

We refer to Theorem \ref{thm: StabilityThm} and rewrite the conditions on $h$ derived for each eigenvalue of $A$ as 
\begin{equation}
   \left|\lambda_\ell h +\frac{1}{4}\right|^2<\frac{1}{16}, \quad \ell = 1,\ldots, d.
\end{equation}
This defines the stability domain as 
\begin{equation}
    \mathscr{D}_{\text{SED}} = \left\{z\in \mathbb{C} : \left|\frac{1}{4} + z\right|<\frac{1}{4}\right \},
\end{equation}
which defines a circle centred at $(-1/4, 0)$ with radius $\frac{1}{4}$. This means that, in order for the stochastic Euler dynamics to be stable, all the products $h\lambda_1,\ldots,h\lambda_{d}$ must lie in $\mathscr{D}_{\text{SED}}$. We compare this to the linear stability domain $\mathscr{D}_{\text{Euler}}$ of the deterministic forward Euler method presented in \cite{Iserles2008}. In this case we have 
\begin{align*}
\mathscr{D}_{\text{Euler}} = \{z\in \mathbb{C} : |1+z|<1\}.
\end{align*}
This defines a circle centred at $(-1,0)$ with radius $1$. This region is significantly larger than the one defined for the stochastic Euler dynamics. This is anticipated since $h$ is a parameter in the stochastic Euler dynamics that represents the average of the generated exponential random variables. Given an eigenvalue $\lambda = -\alpha + i \beta$ and choosing a stepsize parameter that lies within the stability domain of the stochastic Euler dynamics such that $h(\alpha^2+\beta^2)/\alpha <1/2$, we can find 
\begin{equation*}
\begin{aligned}
    \mathbb{P}(|1+\lambda H| <1)&=1-\mathrm{exp\left(-\frac{2\alpha }{h(\alpha^2+\beta^2)}\right)} > 0.9817.
\end{aligned}
\end{equation*}
In Figure \ref{fig: StabilityRegion} we show the stability domains $\mathscr{D}_{\text{Euler}}$ and $\mathscr{D}_{\text{SED}}$, and the probability density of the random stepsizes generated given a stepsize parameter $h$. For two different eigenvalues, we choose an $h$ that lies in the boundary of $\mathscr{D}_{\text{SED}}$. We label the value of $H$ that lies in the boundary of $\mathscr{D}_{\text{Euler}}$, and show that the probability density is significantly lower past this point. This means that for the stochastic Euler dynamics to be stable for linear ODEs, we need a high probability that generated random stepsizes fall within the stability region of the forward Euler method. The non-zero probability that random stepsizes fall outside this region does not affect the stability results. 

\section{Numerical experiments}\label{Section: Numerical experiments}
In the following, we present numerical experiments that corroborate the theoretical results obtained regarding both the strong convergence and stability of the stochastic Euler dynamics. Note that to demonstrate the results concerning the strong convergence of the
stochastic Euler dynamics, we plot the mean square error and compare it to the square of the established order of convergence. We consider two examples, the logistic ODE and the Lorenz-63 system, both of which have a locally Lipschitz vector field, to analyse the local convergence property of the stochastic Euler dynamics. We then show global convergence for a linear ODE
and finish with numerical experiments showing the stability of the stochastic Euler dynamics. 

All numerical experiments were implemented in MATLAB, adapted from \cite{Latz2025}, and the associated code is available in a public repository \footnote{\url{https://github.com/MadalenaRoque/Stochastic-Euler-Dynamics.git}}.

\subsection{Local root mean square truncation error}

We first consider the logistic ODE, as a non-linear ODE with a locally Lipschitz vector field, such that for the ODE given in \eqref{eq: ODE}, we have $f(u) = u(1-u)$. The analytical solution for this ODE is given in \eqref{eq: Logistic exact solution}.

\begin{figure}[ht]
    \centering
\includegraphics[width=1.0\textwidth]{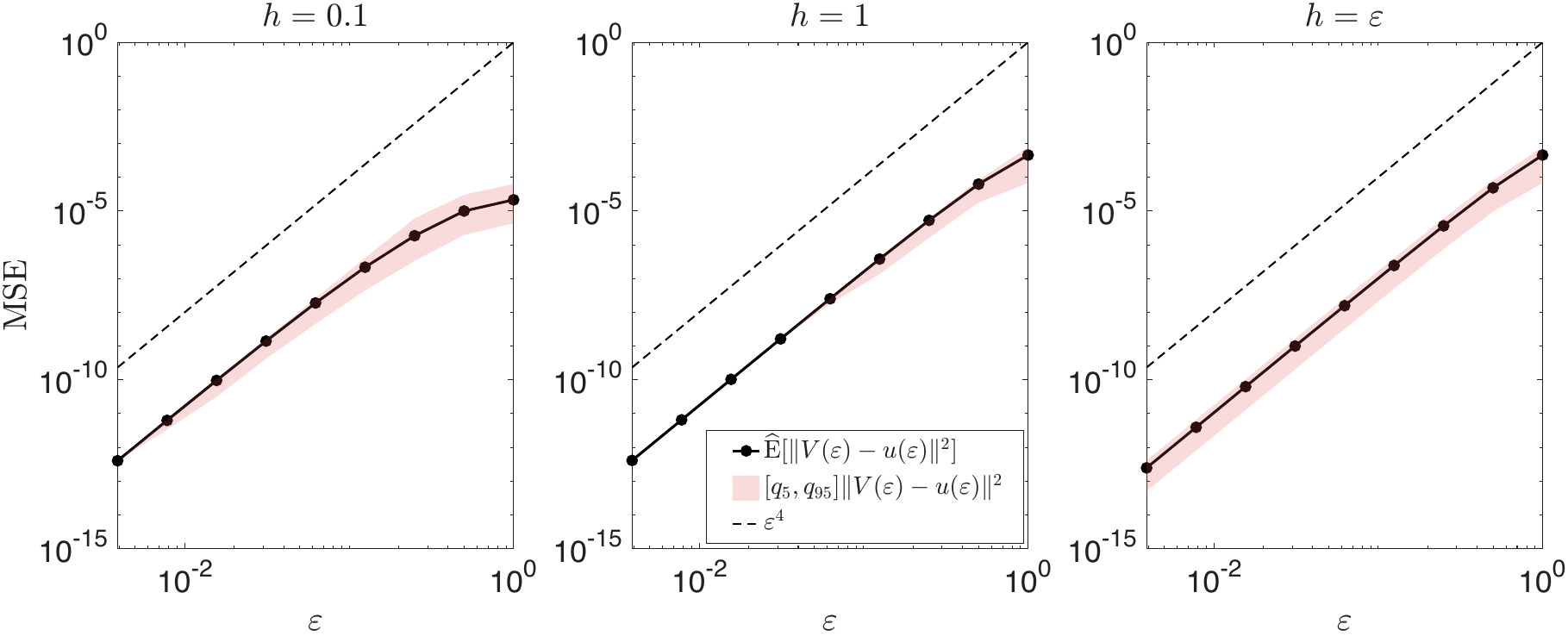} 
    \caption{Estimates of the local mean square truncation error of the stochastic Euler dynamics at multiple time points $\varepsilon > 0$ for the non-linear model problem $u' = u(1-u)$, $u(0) = 0.3$, for $h\in\{0.1,1\}$ and $h=\varepsilon$. The red shaded region represents the $90 \%$ credible region of the squared errors over time. } 
    \label{fig: LocalConv Logistic}
\end{figure}

We estimate the error $\|V(\varepsilon) - u(\varepsilon)\|^2$ for $\varepsilon \in \{2^{-8}, 2^{-7},\ldots, 2^{0}\}$ and $h \in \{0.1, 1.0\}$, as well as $h=\varepsilon$. We use a Monte Carlo simulation with $10^5$ samples to estimate the local mean square truncation error, $\mathbb{E}[\|V(\varepsilon) - u(\varepsilon)\|^2]$, and plot this against $\varepsilon$ on a log-log scale, alongside $\varepsilon^4$ for comparison. In Figure \ref{fig: LocalConv Logistic} we show the results obtained for the ODE $u'=u(1-u)$, $u(0)= 0.3$. As $\varepsilon \downarrow 0$ we observe that the error decreases at a rate of order $\varepsilon^4$. This aligns with the convergence rate of order $\varepsilon^2$ proved in Theorem \ref{thm: LocalConvThm} for the root mean square error of the stochastic Euler dynamics. We also plot the $5^{\text{th}}-95^{\text{th}}$ percentile range of the squared errors, showing how they are distributed with respect to their average for each time point. 

\begin{figure}[htp]
    \centering
\includegraphics[width=0.9\textwidth]{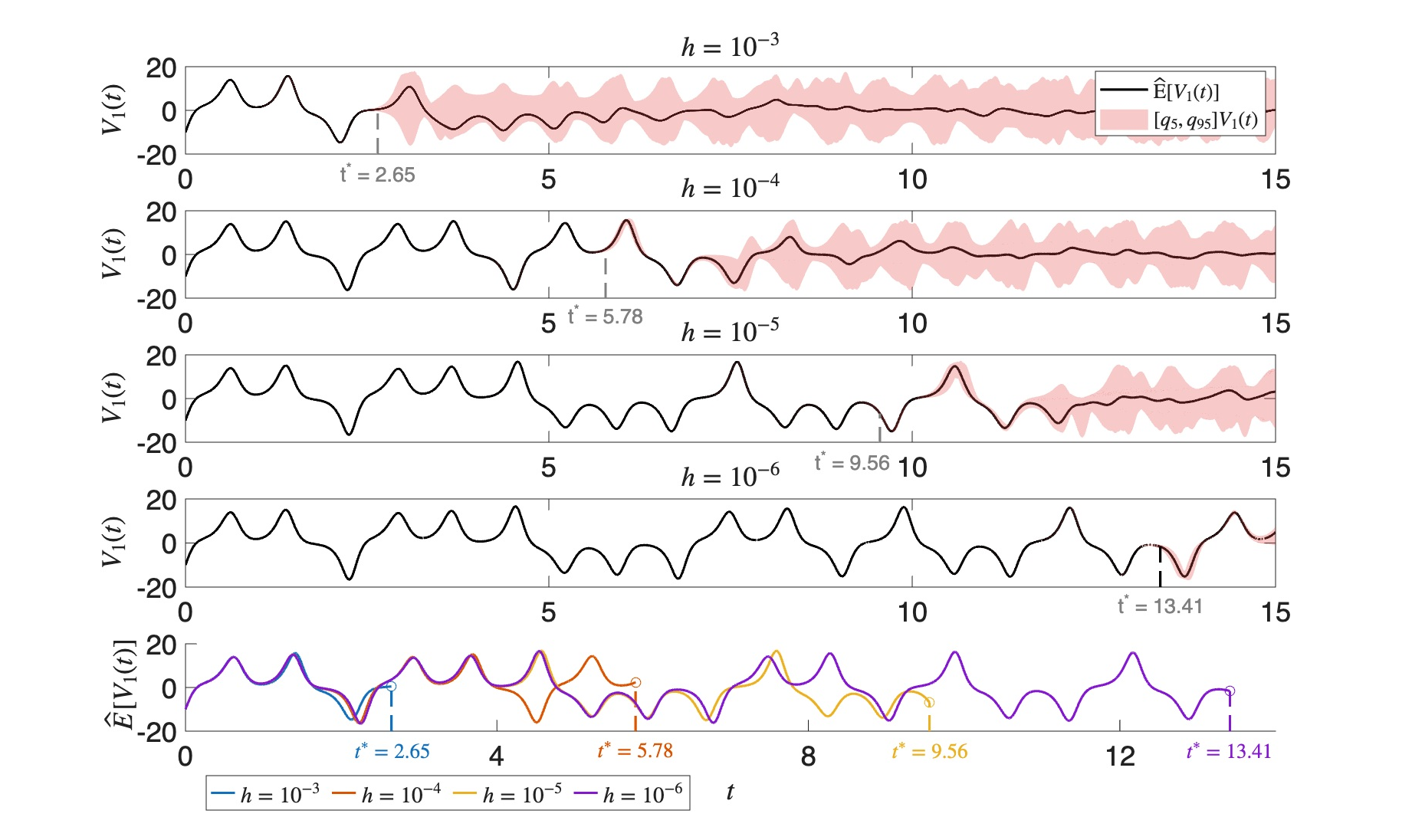} 
    \caption{Average of 20 simulations of the stochastic Euler dynamics approximating the solution of the first component of the Lorenz-63 system \eqref{eq: Lorenz-63}, with decreasing stepsize parameter $h$. The red shaded region represents the $90 \%$ credible region of the approximation of the first component  of the system over time.} 
    \label{fig: RandomtimestepLorenz}
\end{figure}

We now consider the Lorenz-63 system, as defined in \eqref{eq: Lorenz-63}. This is also a non-linear ODE, with a locally Lipschitz vector field. Figure \ref{fig: RandomtimestepLorenz} shows the average trajectory of 20 simulations of the stochastic Euler dynamics approximating the solution of the first component of the Lorenz-63 system for decreasing values of $h$. The shaded region represents the $5^{\text{th}}-95^{\text{th}}$ percentile range, showing the deviation of the approximations from the average trajectory. From this figure, we observe that for a given stepsize parameter $h$, the trajectories remain sufficiently close to each other up to a time $t^*$, which increases as $h$ is reduced. We have labelled the time $t^*$ to be the first time for which the percentile range is greater than $2.0$. This deviation of the approximations from one another can be explained by the chaotic nature of the system. For smaller values of $h$, there is a higher probability that the generated random stepsizes are smaller in value, and hence that the accrued errors for each trajectory are smaller at a fixed time, leading to more prolonged clustering of the trajectories. As time increases, the perturbations generated by the random stepsizes are eventually amplified and trajectories spread. 
 
 We also observe that even for times $t$ where all trajectories closely agree for a given $h$, refining $h$ can lead to a significantly different solution, (see the bottom plot in Figure \ref{fig: RandomtimestepLorenz}). This highlights the chaotic nature of the Lorenz-63 system, and the fact that we can only use the stochastic Euler dynamics to solve this ODE locally in time. 

\begin{figure}[htp]
    \centering
\includegraphics[width=1.0\textwidth]{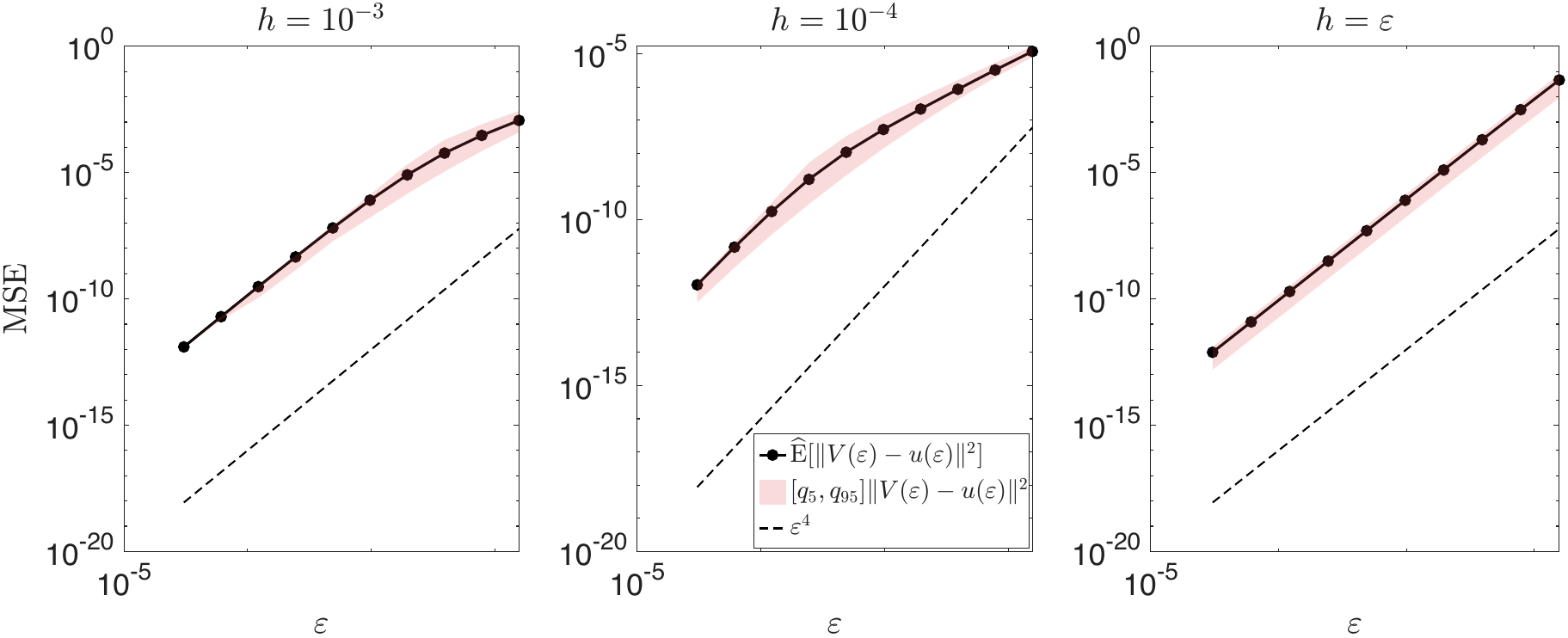} 
    \caption{Estimates of the local root mean square truncation error of the stochastic Euler dynamics at multiple time points $\varepsilon > 0$ regarding the Lorenz-63 problem $h\in\{10^{-3},10^{-4}\}$ and $h=\varepsilon$. The red shaded region represents the $90 \%$ credible region of the squared errors over time.} 
    \label{fig: LocalConv Lorenz}
\end{figure}

We test the local convergence of the stochastic Euler dynamics approximating the solution of the Lorenz-63 system in a similar manner as before, using a Monte Carlo simulation with $10^5$ samples to estimate the local mean square truncation error, $\mathbb{E}[\|V(\varepsilon)-u(\varepsilon)\|^2]$. In this case, the ODE has no analytical solution, so we compare our approximations against a numerical reference solution given by MATLAB \texttt{ode45} with maximum stepsize of $10^{-5}$. We also modify the values of the stepsize parameter to $h\in\{10^{-3}, 10^{-4}\}$ and $h=\varepsilon$, where $\varepsilon \in \{2^{-15},2^{-14}\ldots, 2^{-6}\}$. This is because the system is unstable for higher values of the stepsize parameter $h$. We plot the empirical mean square error in Figure \ref{fig: LocalConv Lorenz}, with the $5^{\text{th}}-95^{\text{th}}$ percentile range, whose behaviour is consistent with the theoretical result.

\subsection{Global Convergence}

\begin{figure}[t]
    \centering
\includegraphics[width=0.52
\textwidth]{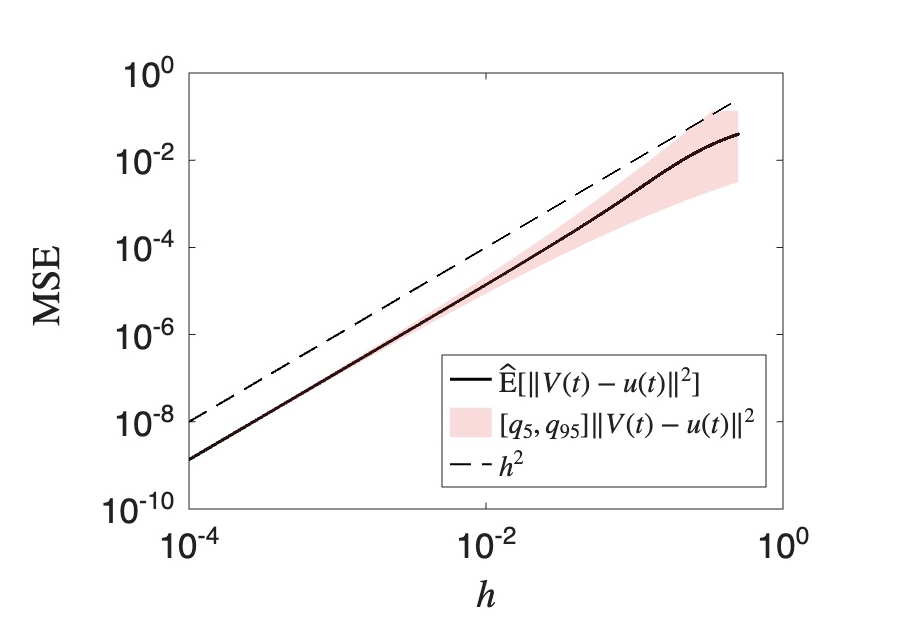} 
    \caption{Estimates of the root mean square truncation error of the stochastic Euler dynamics at time $t=1$ for the linear model problem $u' = -u, u(0) = 1.0$. The red shaded region represents the $90 \%$ credible region of the squared errors over time.} 
    \label{fig: GlocalConv}
\end{figure}

We consider a linear ODE of the form $u'=-u$, $u(0)=1$, and estimate $\|V(t) - u(t)\|^2$ for $t=1$, and $h \in \{10^{-4}, 1.5\cdot10^{-4},\ldots,0.5\}$. We use a Monte Carlo simulation with $10^5$ samples to estimate the mean square error, $\mathbb{E}[(V(1)-u(1))^2]$, and plot this against $h$ values on a log-log scale, alongside $h^2$ for comparison. The results are shown in Figure \ref{fig: GlocalConv}. We observe that as $h$ decreases, the  mean square error decreases at a rate of $O(h^2)$. This supports our earlier results, showing first order convergence. We also plot the $5^{\text{th}}-95^{\text{th}}$ percentile range of the squared errors over time. We observe that as $h\downarrow 0$, the $90 \%$ credible region of the squared errors becomes increasingly narrower. This observed reduction in variance of the squared error is consistent with the decreasing variance of the exponentially distributed stepsizes, which reduce the variability of the numerical solution. 

\subsection{Stability}
\begin{figure}[t]
    \centering
\includegraphics[width=0.95\textwidth]{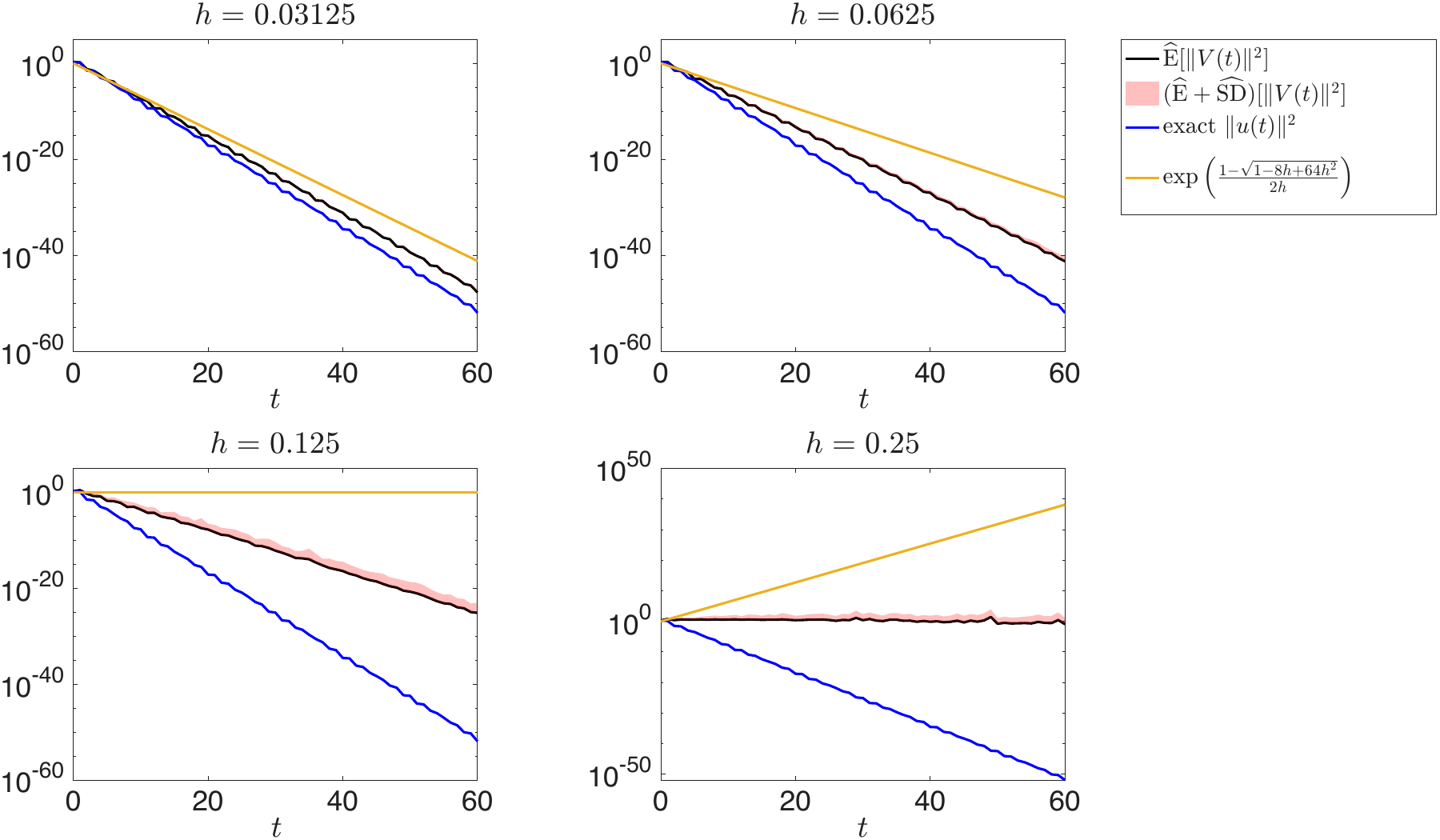} 
\vspace{-0.25cm}

    \caption{Estimated second moments of the stochastic Euler dynamics of system $u'=Au$, with $A$ as in \eqref{eq: matrix stability 1} and $u_0 = [1,1]^T$.} 
    \label{fig:Stability1}
\end{figure}

Consider the linear ODE $u'=Au$ where 
\begin{equation}
A= 
\begin{pmatrix}
    0 &  1\\
    -4& -2
\end{pmatrix},
\label{eq: matrix stability 1}
\end{equation}
and $u(0) = (1,1)^T$. Since the eigenvalues of $A$ are $\lambda_{1,2} = -1\pm \sqrt{3}$, we write $\alpha = 1$ and $\beta = \sqrt{3}$ as in Lemma \ref{lemma: Lyapunov bound}.  We perform a Monte Carlo simulation to estimate $\mathbb{E}[\|V(t)\|^2]$ with $t \in\{0,4,\ldots,60\}$ and $ h (\alpha^2+\beta^2)/\alpha \in\{0.125,0.25, 0.5, 1.0\}$ using $10^5$ samples and show the results in Figure \ref{fig:Stability1}. For each value of $h$, we plot the squared norm of the exact solution, together with the estimated second moment of the stochastic Euler dynamics and the  upper bound  $\exp(-\kappa t)$ derived in Lemma \ref{lemma: Lyapunov bound}. We also show the sample standard deviation of the squared norm of the stochastic Euler dynamics, which increases with $h$. The estimated means in the plots are sampled independently of each other.

According to Lemma \ref{lemma: Lyapunov bound} the expected second moment should stay below $ \exp((1-(1-8 h +64h^2)^{1/2})t/(2h))$,
for $h<0.125$. For greater values of $h$, the rate $\kappa$ becomes negative and the bound is no longer valid. This behaviour is observed in Figure~\ref{fig:Stability1}.

\begin{figure}[]
\includegraphics[width=0.95\textwidth]{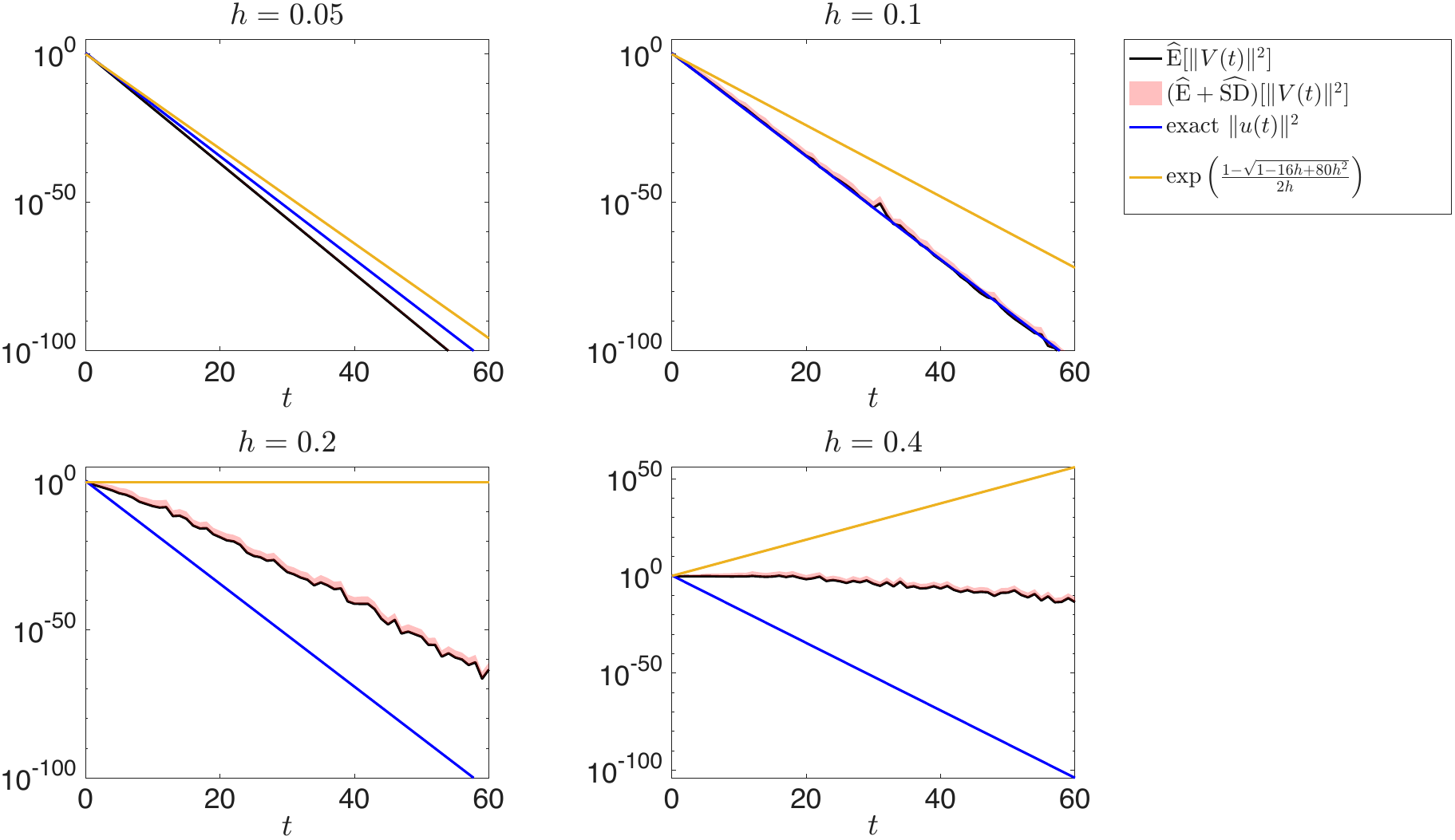} 
\vspace{-0.25cm}

\caption{Estimated second moments of the stochastic Euler dynamics of system $u'=Au$, with $A$ as in \eqref{eq: matrix stability 2} and $u_0 = [1,1]^T$.} 
\label{fig:Stability2}
\end{figure}

We run the same experiment with 
\begin{equation}
A= 
\begin{pmatrix}
    -2 &  -1\\
    1& -2
\end{pmatrix},
\label{eq: matrix stability 2}
\end{equation}
such that the eigenvalues are equal to $-2\pm i$. In this case, we have that $\alpha>\beta$. The consequence of this is that the decay of the system dominates the oscillations, so it decays faster, and the system is stable for a greater range of $h$. This is shown in Figure~\ref{fig:Stability2} which supports the theoretical results in that the expected second moment stays below $\exp((1-(1-16h + 80h^2)^{1/2})t/(2h)),
$
for $h<0.2$.

\section{Conclusions and outlook}\label{Sec: Conclusions}

In this work, we have proved strong convergence of the stochastic Euler dynamics, deriving local and global error bounds for ODEs whose vector fields satisfy local and global Lipschitz conditions, respectively. We have also used  Foster--Lyapunov criteria to derive the conditions for the stepsize parameter $h$ and matrix $A\in \mathbb{R}^{d\times d}$ that ensure stability of the stochastic Euler dynamics. Throughout our analysis, we have been motivated to extend the theoretical applicability of the method proposed by \cite{Latz2025}. We have used numerical experiments to corroborate some of the results for non-linear, and even chaotic, ODEs. 

Possible directions for future research include weakening the assumptions imposed on the vector field $f$ in the strong convergence analysis, as well as extending the stability analysis to matrices $A\in \mathbb{R}^{d\times d}$ that are not diagonalisable over $\mathbb{C}$. The relevance of the latter to physical systems can be illustrated by Example $4.1$ in \cite{Demmel}, which considers a mechanical vibration problem and shows that a non-diagonalisable matrix arises in a critically damped case, which is asymptotically stable. In this case, \cite{Iserles2008} notes that Jordan factorization can be used to show asymptotic stability and derive the linear stability domain of the forward Euler method. A similar approach may prove useful in establishing the Lyapunov inequality in our analysis. 
We have discussed how the stochastic Euler dynamics can be implemented to chaotic ODEs, yielding a distribution of approximations that may provide greater information about the system's behaviour than the single trajectory generated by the corresponding deterministic method. Further research can be done in this area, to determine whether the trajectories of the stochastic Euler dynamics reproduce, in a statistical sense, the structure of the system's attractor. We anticipate that the tools developed for continuous-time Markov processes will facilitate the analysis of random discretisations of chaotic ODEs.

\section*{Acknowledgements}

The authors thank Marcus Webb for insightful discussions. During the development of the manuscript, the authors have profited from discussions with ChatGPT. The authors assume responsibility for all content.
\section*{Funding}
M.R.\ is grateful to be funded through an EPSRC Doctoral Landscape Award. S.L.C. is grateful for EPSRC award UKRI5101.
\bibliography{library}

@article{Latz2025,
    author = {Latz, Jonas},
    title = {The random timestep {E}uler method and its continuous dynamics},
    journal = {IMA Journal of Numerical Analysis},
    pages = {draf096},
    year = {2025},
    doi = {10.1093/imanum/draf096},
}

@article{JENTZEN2009346,
title = {{A random Euler scheme for Carathéodory differential equations}},
journal = {Journal of Computational and Applied Mathematics},
volume = {224},
number = {1},
pages = {346-359},
year = {2009},
issn = {0377-0427},
doi = {https://doi.org/10.1016/j.cam.2008.05.060},
url = {https://www.sciencedirect.com/science/article/pii/S0377042708002136},
author = {A. Jentzen and A. Neuenkirch}
}

@article{STENGLE199025,
title = {{Numerical methods for systems with measurable coefficients}},
journal = {Applied Mathematics Letters},
volume = {3},
number = {4},
pages = {25-29},
year = {1990},
issn = {0893-9659},
doi = {https://doi.org/10.1016/0893-9659(90)90040-I},
url = {https://www.sciencedirect.com/science/article/pii/089396599090040I},
author = {Gilbert Stengle}
}

@article{Eisenmann,
	author = {Eisenmann, Monika and Kov{\'a}cs, Mih{\'a}ly and Kruse, Raphael and Larsson, Stig},
	date = {2019/12/01},
	doi = {10.1007/s10208-018-09412-w},
	id = {Eisenmann2019},
	isbn = {1615-3383},
	journal = {Foundations of Computational Mathematics},
	number = {6},
	pages = {1387--1430},
	title = {{On a Randomized Backward Euler Method for Nonlinear Evolution Equations with Time-Irregular Coefficients}},
	url = {https://doi.org/10.1007/s10208-018-09412-w},
	volume = {19},
	year = {2019}}

@article{HMT,
author = {Halko, N. and Martinsson, P. G. and Tropp, J. A.},
title = {Finding Structure with Randomness: Probabilistic Algorithms for Constructing Approximate Matrix Decompositions},
journal = {SIAM Review},
volume = {53},
number = {2},
pages = {217-288},
year = {2011},
doi = {10.1137/090771806},
}

@book{Iserles2008,
    author = {Iserles, Arieh } ,
    title = {A First Course in the Numerical Analysis of Differential Equations} ,
    publisher = {Cambridge University Press}  ,
    edition ={2},
    series = {Cambridge {Texts} in {Applied} Mathematics},
    year = {2008}
}

@inbook{DirichletDist,
author = {Wang Ng, Kai and Tian, Guo-Liang and Tang, Man-Lai},
year = {2011},
title = {Dirichlet Distribution},
booktitle = {Dirichlet and Related Distributions: Theory, Methods and Applications},
publisher = {John Wiley \& Sons, Ltd},
chapter = {2},
pages = {37-96},
doi = {10.1002/9781119995784.ch2},
}

@book{MatrixAnalysis,
    author = {Horn, Roger A. and Johnson, Charles R. } ,
    title = {Matrix Analysis} ,
    publisher = {Cambridge University Press}  ,
    year = {1985},
    doi = {10.1017/CBO9780511810817}
}

@article{Meyn&Tweedie,
    author = {Meyn, Sean P. and Tweedie, R.L.},
    title ={Stability of {M}arkovian Processes III: {F}oster-{L}yapunov Criteria for Continuous-Time Processes} ,
    journal = {Advances in Applied Probability} ,
    pages = {518-548},
    volume = {25},
    number = {3},
    year = {1993},
    doi = {10.2307/1427522},
}

@article{LatzCorrection,
    author = {Latz, Jonas and Roque, Madalena },
    title = {Correction to: The random timestep {E}uler method and its continuous dynamics},
    journal = {IMA Journal of Numerical Analysis},
    pages = {drag063},
    year = {2026},
    month = {09},
    issn = {0272-4979},
    doi = {10.1093/imanum/drag063},
    }

@article{Conrad2017,
  title={Statistical analysis of differential equations: introducing probability measures on numerical solutions},
  author={Conrad, Patrick R. and Girolami, Mark and Särkkä, Simo and Stuart,Andrew and Zygalakis, Konstantinos},
  journal={Statistics and Computing},
  volume={27},
  number={4},
  pages={1065-1082},
  year={2017},
  doi={10.1007/s11222-016-9671-0},
}

@article{Abdulle2020,
  title={Random time step probabilistic methods for uncertainty quantification in chaotic and geometric numerical integration},
  author={Abdulle, Assyr and Garegnani, Giacomo},
  journal={Statistics and Computing},
  volume={30},
  number={4},
  pages={907-932},
  year={2020},
  doi={10.1007/s11222-020-09926-w},
}

@article{Latz2021,
    author = {Latz, Jonas} ,
    title = {Analysis of stochastic gradient descent in continuous time},
    journal = {Statistics and Computing},
    volume ={31},
    number = {4},
    pages = {39},
    year = {2021}, 
    doi = {10.1007/s11222-021-10016-8}, 
}

@article{Lorenz,
  title={Determinsitic Nonperiodic Flow},
  author={Lorenz, Edward},
  journal={Journal of the Atmospheric Sciences},
  volume={20},
  number={2},
  pages={130-141},
  year={1963},
  doi={10.1175/1520-0469(1963)020<0130:DNF>2.0.CO;2},  
}

@article{Davis,
  title={Piecewise-deterministic {Markov} Processes: A General Class of Non-Diffusion Stochastic Models },
  author={Davis, M.H.A},
  journal={Journal of the Royal Statistical Society. Series B (Methodological)},
  volume={46},
  number={3},
  pages={353-388},
  year={1984},
  doi={},
  url={https://www.jstor.org/stable/2345677}
}

@article{Bessel ,
  title={The integrals in {Gradshteyn} and {Ryzhik}. Part 22: {Bessel-K} functions},
  author={Glasser, Larry and T. Kohl, Karen and  Koutschan, Christoph and   H. Moll, Victor and Straub, Armin},
  journal={Scientia Series A: Mathematical Sciences,},
  volume={22},
  pages={129-151},
  year={2025},
  url={https://revistas.usm.cl/scientia/article/view/184},
}

@book{HandbookFUnctions,
    author = {Abramowitz, Milton and Stegun, Irene A.},
    title = {Handbook of Mathematical Functions},
    publisher = {Dover Publications}  ,
    year = {1972}
}

@article{Kloeden-Lorenz,
    author = {Kloeden, P.E. and Lorenz,J.},
    title = {Stable attracting sets in dynamical syste,s and in their one-step discretizations },
    journal = {SIAM Journal of Numerical Analysis } ,
    year = {1986}, 
    volume = {23},
    number = {5},
    pages = {986-995},
    doi = {10.1137/0723066},
}

@article{Grune,
    author = {Grüne, Lars} ,
    title = {Attraction rates, robustness, and discretization of attractors},
    journal = {SIAM Journal of Numerical Analysis} ,
    year = {2003},
    volume = {41},
    number = {6},
    pages = {2096-2113},
    doi = {10.1137/S003614290139411X},
}

@article{ErgodicTheory,
    author = {Eckmann,J.-P and Ruelle,D.} ,
    title = {Ergodic theory of chaos and strange attractors},
    journal = {Reviews of Modern Physics} ,
    year = {1985},
    volume = {57},
    number = {3},
    pages = {617-656},
    doi = {10.1103/RevModPhys.57.617},
}

@book{Henning,
  author = {Hennig, Philipp and Osborne, Michael A. and Kersting, Hans P.},
  doi = {10.1017/9781316681411},
  publisher = {Cambridge University Press},
  title = {Probabilistic Numerics: Computation as Machine Learning},
  year = {2022}
}

@article{Skilling,
  author = {Skilling, J.},
  journal = {Maximum Entropy and Bayesian Methods, Seattle},
  title = {Bayesian solution of ordinary differential equations},
  year = {1991}
}

@book{Demmel,
    author = {Demmel, James W.} ,
    title = {Applied Numerical Linear Algebra},
    publisher = {Society for Industrial and Applied Mathematics},
    year = {1997}
}

@article{tronarp2019,
  title = {Probabilistic Solutions to Ordinary Differential Equations as Nonlinear {B}ayesian Filtering: A New Perspective},
  author = {Tronarp, Filip and Kersting, Hans and Särkkä, Simo and Hennig, Philipp},
  journal = {Statistics and Computing},
  volume = {29},
  number = {6},
  pages = {1297--1315},
  year = {2019},
  doi = {10.1007/s11222-019-09900-1},
}

@article{Chkrebtii2013,
  author = {Chkrebtii, O. and Campbell, D.A. and Girolami, M.A. and Calderhead, B.},
  journal = {Bayesian Analysis},
  title = {{B}ayesian Uncertainty Quantification for Differential Equations},
  year = {2013},
  pages = {1239-1267},
  doi = {10.1214/16-BA1017},
}

@article{Yoshida2025,
    author = {Yoshida, Naoki and Nakakita, Shogo and Imaizumi,Masaaki},
    title = {Effect of Random Learning Rate: Theoretical Analysis of {SGD} Dynamics in Non-Convex Optimization via Stationary Distribution},
    journal = {Transactions on Machine Learning Research},
    issn = {2835 - 8856},
    year = {2025}, 
    url = {https://openreview.net/forum?id=RPtKkNx9ZK}
}
\bibliographystyle{plain}
\end{document}